\documentclass[11pt]{amsart}
\usepackage[T1]{fontenc}
\usepackage{lmodern}
\usepackage{amsmath,amssymb,mathtools,booktabs,array}
\usepackage[hmargin=1.12in,vmargin=1.07in,letterpaper]{geometry}
\usepackage[expansion=false]{microtype}
\usepackage{xcolor}
\usepackage[colorlinks=true,linkcolor=blue!45!black,citecolor=blue!45!black,urlcolor=blue!45!black]{hyperref}
\hypersetup{pdftitle={Sharp Bounds for Solvable Automorphism Groups of Curves in Odd Characteristic},pdfauthor={Ahmad Kazemifard},pdfsubject={Extremal actions, ramification and Newton polygons},pdfkeywords={Newton polygons, automorphism groups, solvable groups, ramification}}
\newtheorem{theorem}{Theorem}[section]
\newtheorem{lemma}[theorem]{Lemma}
\newtheorem{proposition}[theorem]{Proposition}
\newtheorem{corollary}[theorem]{Corollary}
\theoremstyle{definition}

\theoremstyle{remark}
\newtheorem{remark}[theorem]{Remark}
\newtheorem{example}[theorem]{Example}
\newcommand{\Aut}{\operatorname{Aut}}
\newcommand{\NP}{\operatorname{NP}}
\newcommand{\ord}{\operatorname{ord}}
\newcommand{\End}{\operatorname{End}}
\newcommand{\F}{\mathbb F}
\newcommand{\Q}{\mathbb Q}
\newcommand{\Pp}{\mathbb P}
\allowdisplaybreaks[2]
\title[Solvable automorphism groups of curves]{Sharp Bounds for Solvable Automorphism Groups\\ of Curves in Odd Characteristic}
\author{Ahmad Kazemifard}
\address{Shahid Chamran University of Ahvaz, Ahvaz, Iran}
\date{}
\begin{document}
\lefthyphenmin=3
\righthyphenmin=3
\begin{abstract}
Let $G$ be a solvable automorphism group of a curve of genus $g\ge2$ in odd characteristic $p$. Assume that the curve has positive $p$-rank or that $O_p(G)=1$. We prove the sharp bound $|G|\le320((g+1)/6)^{3/2}$ and determine the equality case. We also classify all actions for which $|G|>\max\{108(g-1),\sqrt2\,(g-1)^{3/2}\}$. There are four families, and in each case $G$ is the full automorphism group. Two families are ordinary; the other two are their quadratic pullbacks and have Newton slopes $0,1/2,1$. Writing $w=g-1$, we obtain sharp bounds for large genus with first two terms $2w^{3/2}+4w$ in general and $\sqrt2\,w^{3/2}+\frac52w$ in the nonordinary case. These two bounds are attained for infinitely many genera in every odd characteristic. A genus-$129$ cover of the Hermitian quartic shows that the coefficient $108$ cannot be reduced. We compute its Newton polygon and full automorphism group. We also classify curves admitting an elementary abelian $p$-group of order $g+1$.
\end{abstract}
\maketitle

\section{Introduction}
Let $k$ be an algebraically closed field of characteristic $p>2$, and let $X/k$ be a smooth projective connected curve of genus $g\ge2$. Write $J_X$ for its Jacobian, $G_X=\Aut_k(X)$ and $f=f(X)$ for its $p$-rank, the multiplicity of slope zero in the Newton polygon of $J_X$. The curve is ordinary if $f=g$. Throughout, $G\le G_X$ is solvable. Our standing hypothesis is
\begin{equation}\label{eq:standing}
 f>0\qquad\text{or}\qquad O_p(G)=1,
\end{equation}
where $O_p(G)$ is the largest normal $p$-subgroup. We set
\[
 w=g-1,\qquad L=\frac{|G|}{w},\qquad C=\frac{27}{\sqrt8}.
\]

Korchm\'aros and Montanucci \cite[Theorem~1.1]{KMord} proved the bound $34(g+1)^{3/2}$ for solvable groups on ordinary curves in odd characteristic. For solvable groups on curves of positive $p$-rank, Giulietti and Korchm\'aros \cite[Theorem~1.1]{GK} obtained $84p\,g^2/(p-2)\le252g^2$. We extend the exponent $3/2$ to positive $p$-rank and determine the best coefficient in a bound of the form $K(g+1)^{3/2}$. Our bounds concern automorphisms over $k$. For solvable groups defined over a fixed finite field, Stichtenoth, Xing and Xing \cite[Theorem~4.6]{SXX} prove linear bounds with constants depending on that field. Bounds in terms of the $p$-rank are given in \cite{GKT}. Some restriction is essential even for solvable groups. A Hermitian curve of parameter $q$ has $p$-rank zero and genus $q(q-1)/2$, and its rational point stabilizer has order $q^3(q^2-1)$ with nontrivial $p$-core \cite{HK}.

The quadratic bound $|\Aut(X)|<500g^2$ in \cite[Theorem~1.1]{TafPR} applies to curves of positive $p$-rank without a solvability assumption. The boundary and gap results in \cite{TafGap} concern $p$-subgroups fixing a point, under the hypothesis that the full automorphism group fixes no point. Here we treat solvable groups under \eqref{eq:standing}, prove sharp bounds of order $g^{3/2}$, and classify the actions above the threshold in Theorem~\ref{thm:gap}.

\begin{theorem}\label{intro:solv}
Under \eqref{eq:standing} one has
\[
 |G|\le B(g):=\max\{80w,Cw^{3/2}\}
 \le 320\left(\frac{g+1}{6}\right)^{3/2}.
\]
Both coefficients in the maximum are necessary. Equality in the last bound holds precisely for the full group of the ordinary genus-five curve \eqref{eq:five} in characteristic five. The equality $|G|=Cw^{3/2}>80w$ occurs for a unique action up to isomorphism, in genus $129$ and characteristic three.
\end{theorem}

Our second result describes the groups of large order at each genus. For an $\F_p$-space $W$ of reduced Laurent polynomials in $x$, let $X_W$ denote the smooth model obtained by adjoining a root of $z^p-z=F$ for each member $F$ of a basis of $W$. Here reduced means that the constant term vanishes and every exponent is prime to $p$. For a power $q=p^a$, $a\ge1$, a parameter $c\in k^\times$ and $d\in\{1,2\}$, put
\begin{align}
 W^-_d(q,c)&=\{r x^d+c s x^{-d}\mid r,s\in\F_q\},\label{eq:split}\\
 W^+_d(q,c)&=\{r x^d+c r^q x^{-d}\mid r\in\F_{q^2}\}.\label{eq:graph}
\end{align}
We call these the split and graph spaces, respectively. In the two cases let $G^\pm_d(q,c)$ be the group of all lifts of
\[
 x\longmapsto \zeta x,\qquad x\longmapsto \alpha/x,
 \qquad \ord(\zeta)=d(q\pm1),\qquad \alpha^d=c.
\]
More precisely, we take the inverse image of the group generated by these maps in the normalizer of the deck group. The signs in the formulas agree with the superscripts.

\begin{theorem}\label{thm:gap}
Suppose \eqref{eq:standing} holds. If
\begin{equation}\label{eq:high}
 |G|>\max\{108w,\sqrt2\,w^{3/2}\},
\end{equation}
then the pair $(X,G)$ is isomorphic to one of the actions $(X_{W^\pm_d(q,c)},G^\pm_d(q,c))$ in the table. In particular $G=G_X$. In each row the deck group is elementary abelian of order $q^2$ and the quotient is dihedral of order $2d(q\pm1)$.
\[
\begin{array}{@{}c@{\qquad}c@{\qquad}r@{\qquad}r@{\qquad}r@{}}
\toprule
 W & d & w & f & |G|\\
\midrule
 W^-_1 &1&q^2-2q &(q-1)^2&2q^2(q-1)\\
 W^+_1 &1&q^2-2 &q^2-1&2q^2(q+1)\\
 W^-_2 &2&2q^2-3q &(q-1)^2&4q^2(q-1)\\
 W^+_2 &2&2q^2-3 &q^2-1&4q^2(q+1)\\
\bottomrule
\end{array}
\]
Conversely all four rows occur and satisfy \eqref{eq:high} for all sufficiently large $q$. In all four cases the Newton polygon is
\begin{equation}\label{eq:npfour}
 \NP(J_X)=0^f\oplus(1/2)^{2(g-f)}\oplus1^f ,
\end{equation}
where the exponents denote multiplicities. The constant $108$ in \eqref{eq:high} cannot be decreased.
\end{theorem}

In particular, a single slope outside $\{0,1/2,1\}$ forces the reverse weak inequality in \eqref{eq:high}. Even if the slopes lie in that set, a genus and $p$-rank absent from the table give the same obstruction. If a solvable subgroup satisfying \eqref{eq:standing} exceeds the threshold, the polygon determines the full group up to isomorphism by Corollary~\ref{cor:recover}. Proposition~\ref{prop:deform} shows why the size hypothesis matters. On the same nonordinary polygon in genus $6960$ the full group can have order $13924$ or $835440$.

For $d=1,2$ let $Q_d=Q_d(w)$ be the positive real solution of $dQ_d^2-(d+1)Q_d=w$ and put
\begin{equation}\label{eq:functions}
 Q_d=\frac{d+1+\sqrt{(d+1)^2+4dw}}{2d},\qquad
 F_d(w)=2dQ_d^2(Q_d-1).
\end{equation}
\begin{theorem}\label{thm:envelopes}
Under \eqref{eq:standing} one has
\[
 |G|\le \max\{108w,F_1(w)\}.
\]
If the action is outside the first two rows of Theorem~\ref{thm:gap}, in particular if $X$ is nonordinary, then
\[
 |G|\le \max\{108w,F_2(w)\}.
\]
For each $d$, equality with $F_d(w)>108w$ occurs precisely for a split action with that value of $d$ in the table, with $q=Q_d(w)$. In every fixed odd characteristic both bounds are attained for infinitely many genera. As $w\to\infty$,
\begin{align*}
 F_1(w)&=2w^{3/2}+4w+O(\sqrt w),\\
 F_2(w)&=\sqrt2\,w^{3/2}+\tfrac52w+O(\sqrt w).
\end{align*}
Consequently both displayed coefficients in each expansion are optimal, even if the first bound is restricted to ordinary curves and the second to curves of positive $p$-rank less than $g$.
\end{theorem}

The first split family is of Artin--Schreier--Mumford type \cite{MZ,KMS}. The graph with $d=1$ and $c=1$ is Nakajima's example \cite[remark after Theorem~3]{NakPR}, also called the Singer curve \cite[Example~3.4 and Remarks~3.5--3.6]{BNZ}. For $c=1$ and $q>7$ the full group of the latter is determined in \cite[Theorem~5.1]{BNZ}. The split family with $d=2$ includes Stichtenoth's example with exponent two studied in \cite{KMS}. We classify the pair consisting of the curve and the given subgroup. The upper bounds apply to every solvable subgroup satisfying \eqref{eq:standing}, so the proof must also consider actions on intermediate quotients.

As a further application, Theorem~\ref{thm:elementary-genus} describes all curves admitting an elementary abelian $p$-group of order $g+1$, without \eqref{eq:standing}. Their Artin--Schreier spaces have either two simple poles or one pole of order three. The scalar equations in \cite[Theorem~1.5, p.~313]{MZ} occur as special cases. Remark~\ref{rem:MZ} compares them with the ordinary graph family. In the ordinary case, Theorem~\ref{thm:normal} and Corollary~\ref{cor:normal} also determine the full automorphism group from the coefficient space, with one exception in genus two.

\subsection*{Outline of the proof}
We use induction on the genus, as in \cite[\S3]{KMord}. If $O_p(G)\ne1$, we choose a minimal normal subgroup inside it. Otherwise we choose any minimal normal subgroup. In the second case the $p$-core of the quotient acts faithfully on this subgroup. We bound its order using representations in characteristic different from $p$ and the higher ramification groups.

Section~\ref{sec:prelim} collects the prerequisites. Sections~\ref{sec:local} and~\ref{sec:solv} prove the finite bound and determine the equality case in genus five. Section~\ref{sec:models} gives the four families and their Newton polygons. In Section~\ref{sec:high}, the large-order hypothesis excludes every remaining induction step. This reduces the proof to a cover of the line with two branch points. The two leading coefficients in its Artin--Schreier space then give the four families. Section~\ref{sec:limits} proves the sharp bounds for large genus. Section~\ref{sec:two} determines the full automorphism groups and classifies curves with an elementary abelian $p$-group of order $g+1$. Section~\ref{sec:herm} treats the equality case in genus $129$ and proves that $108$ is optimal.

\section{Preliminaries}\label{sec:prelim}

We collect the facts used in the proofs. All curves and automorphisms are
defined over the algebraically closed field $k$ of characteristic $p>2$.

\subsection{Ramification}
Let $A\le\Aut_k(Z)$ be finite, and put $Y=Z/A$.
For $P\in Z$, write $A_P=A_0(P)$ for its stabilizer and $A_i(P)$ for
the lower ramification groups. Since $k$ is algebraically closed, the
stabilizer is also the inertia group. Hilbert's different formula and
Riemann--Hurwitz give
\[
 d_P=\sum_{i\ge0}(|A_i(P)|-1),\qquad
 2g(Z)-2=|A|(2g(Y)-2)+\sum_{P\in Z}d_P.
\]
In particular, $g(Y)<g(Z)$ if $g(Z)\ge2$ and $A\ne1$.
For a $p$-group $S$, Deuring--Shafarevich gives
\[
 f(Z)-1=|S|(f(Z/S)-1)+\sum_{P\in Z}(|S_P|-1).
\]
We use these formulas as in \cite[Ch.~11]{HK}.
Since $S_0(P)=S_1(P)$, their difference yields
\begin{equation}\label{eq:defect}
 2\delta(Z)=2|S|\delta(Z/S)
   +\sum_{P\in Z}\sum_{i\ge2}(|S_i(P)|-1),
 \qquad \delta(Z)=g(Z)-f(Z).
\end{equation}
Thus a $p$-group acting on an ordinary curve has ordinary quotient and
trivial second lower groups. An action is weakly ramified if all second lower ramification groups are trivial.
If $f(Z)=0$ and $S\ne1$, then $S$ fixes exactly one point and acts freely
elsewhere. Indeed, Deuring--Shafarevich, divided by $|S|$, gives
\[
 1-\frac1{|S|}=f(Z/S)+\sum_{\text{short orbits}}\left(1-\frac1{e}\right).
\]
Each summand is at least $1-1/p>1/2$, so there is exactly one, with
$e=|S|$ and $f(Z/S)=0$.

The tangent character identifies $A_0(P)/A_1(P)$ with a cyclic group of
order prime to $p$; $A_1(P)$ is the unique Sylow $p$-subgroup of $A_P$.
For $i\ge1$, the coefficient of degree $i+1$ in a local parameter embeds
$A_i(P)/A_{i+1}(P)$ in $(k,+)$. Conjugation by an element with tangent
multiplier $\lambda$ acts on this image through $\lambda^i$ or its inverse, according to the convention for the action.
Lower numbering is compatible with subgroups, and upper numbering is
compatible with quotients. In an abelian local extension every upper
jump is an integer, by Hasse--Arf. These statements are
\cite[Ch.~IV, \S\S2--3]{Serre}.

\subsection{Finite groups}
A minimal nontrivial normal subgroup of a finite solvable group is
elementary abelian. A normal Hall subgroup has a complement by
Schur--Zassenhaus. Every proper subgroup $U$ of a finite $p$-group $S$
satisfies $U<N_S(U)$, and every nontrivial normal subgroup of $S$ meets
$Z(S)$ nontrivially. Representations of a finite group over a field whose characteristic does not divide its order are semisimple. We also use Schur's lemma and Frobenius reciprocity.

\begin{lemma}\label{lem:mono}
Let $S$ be a finite $p$-group acting on a vector space over an algebraically closed field of characteristic different from $p$. Every irreducible representation $V$ of degree $b$ is induced from a linear character of a subgroup of index $b$. If $b>1$, the conjugation representation on $\End(V)$ contains a nontrivial linear character of order $p$.
\end{lemma}
\begin{proof}
Factor out the kernel. If the image is nonabelian, choose $x$ in its second center $Z_2(S)$ whose image has order $p$ in $Z_2(S)/Z(S)$. Then $[S,x]$ is a nontrivial subgroup of $Z(S)$ of exponent $p$. By Schur's lemma these commutators act by scalars, and the line spanned by the matrix of $x$ affords the asserted nontrivial character of order $p$. The subgroup generated by $x$ and $Z(S)$ is abelian and normal. By Clifford theory its weight spaces form one orbit under $S$, with more than one weight since $x$ is not scalar. The stabilizer of one weight acts irreducibly on its weight space, and induction from that stabilizer gives $V$. Induction on the group order and transitivity of induction finish the proof, the abelian case being immediate. Pulling back from the faithful image gives the result for $S$.
\end{proof}

Let $T$ be an $\F_p$-linear operator of finite order prime to $p$.
Its eigenvalues form Frobenius orbits. The orbit of an eigenvalue
$\eta$ has length $[\F_p(\eta):\F_p]$; for $\eta$ of order $M>1$,
this length is $\ord_M(p)$. The projection onto the sum of eigenspaces
belonging to one orbit is a polynomial in $T$, by the Chinese remainder
theorem. The multiplicative group of a finite field is cyclic. Hence
the norm $a\mapsto a^{q+1}$ from $\F_{q^2}^\times$ onto
$\F_q^\times$ is surjective.

For a curve of genus $h\ge2$, every abelian automorphism group has order
at most $4h+4$ in odd characteristic \cite{Na}. A point stabilizer on an
elliptic curve has order at most $12$ \cite[Ch.~11]{HK}.

We also use the following description of a finite solvable subgroup
$H\le\operatorname{PGL}_2(k)$. Either $H$ fixes a point, preserves an
unordered pair of points, or normalizes a Klein four-group. In the first
case, after choosing a coordinate, $H=A\rtimes C_m$, where $A$ is a
finite additive subgroup of $k$ and the complement acts by scalars. If
$|A|>1$, then $m\mid |A|-1$. In the second case, the subgroup fixing
both points is cyclic of order prime to $p$ and has index at most two.
In the third case, $|H|\le24$, and every orbit of the Klein four-group
has even size.

For $H\ne1$, choose a minimal normal elementary abelian subgroup
$N_0$ of $H$. If $N_0$ is a $p$-group, its unique fixed point is fixed by
$H$. Otherwise, commutativity makes $N_0$ preserve the two fixed points
of any nonidentity element. The subgroup fixing both is cyclic, so
$N_0$ is cyclic or a Klein four-group. The cyclic case gives the invariant
pair. The centralizer of a Klein four-group is itself, as one sees from
$x\mapsto-x$ and $x\mapsto1/x$; its normalizer therefore has order at
most $4\cdot6$. The point stabilizers of the Klein four-group are tame and cyclic, so its orbits
have size two or four.

\subsection{Covers of the line and Jacobians}
A smooth projective curve admitting a nonconstant map from $\Pp^1$
is rational, by L\"uroth's theorem.

For a hyperelliptic curve of genus at least two, the rational subfield
of index two in its function field is unique
\cite[Proposition~6.2.4(a), p.~226]{Stichtenoth}.
Its deck involution is therefore central in the full automorphism
group, and every automorphism preserves its fixed point set.
In odd characteristic this set has $2g+2$ points by Riemann--Hurwitz.

Put $\wp(R)=R^p-R$. Artin--Schreier theory identifies an elementary
abelian $p$-cover of the $x$-line with a finite-dimensional
$\F_p$-subspace $W\subset k(x)/\wp(k(x))$. A basis $F_1,\ldots,F_r$
gives its function field by the equations $z_i^p-z_i=F_i$.
The deck group is naturally $W^\vee=\operatorname{Hom}_{\F_p}(W,\F_p)$,
with pairing
\[
 (\sigma,F)\longmapsto\sigma(z_F)-z_F,\qquad z_F^p-z_F=F.
\]
An automorphism of the line lifts to an isomorphism between two such covers exactly when its pullback identifies their spaces.

If the cover is unramified outside $0,\infty$, each class has a unique
reduced Laurent representative: its constant term is zero and every
nonzero exponent is prime to $p$. Existence follows by reducing pole
orders and removing the constant; uniqueness follows because a pole of
$\wp(R)$ has order divisible by $p$. For a nonzero reduced $F$ with
$r$ poles of orders $j_1,\ldots,j_r$, the cyclic cover $Z_F$ satisfies
\[
 g(Z_F)=\frac{p-1}{2}\left(\sum_{i=1}^r(j_i+1)-2\right),
 \qquad f(Z_F)=(p-1)(r-1).
\]
The genus formula is \cite[Proposition~3.7.8]{Stichtenoth}; the rank
formula follows from Deuring--Shafarevich. At a point of the line, the
annihilator of inertia in $W$ consists of the classes whose reduced
representative is regular there. In a cyclic degree-$p$ cover, a reduced
pole of order $j$ has ramification jump $j$ and local conductor $j+1$,
again by \cite[Proposition~3.7.8]{Stichtenoth}.

For any quotient map $\pi:Z\to Z/U$, norm and pullback on Jacobians
satisfy
\[
 \pi_*\pi^*=[|U|],\qquad
 \pi^*\pi_*=\sum_{\sigma\in U}\sigma.
\]
These identities hold also for wild covers, by their action on point
divisors. In particular $J_{Z/U}$ is an isogeny factor of $J_Z$;
ordinarity, $p$-rank zero and supersingularity therefore pass to quotients.

The following decomposition is a special case of the method of Kani and Rosen \cite{KR}. Let $\Delta\le\Aut_k(Z)$ be elementary abelian, with quotient $Y=Z/\Delta$. For each
hyperplane $L\le \Delta$, put $Y_L=Z/L$ and let $A_L$ be the reduced identity
component of the kernel of the norm $J_{Y_L}\to J_Y$. Then
\begin{equation}\label{eq:prym}
 J_Z\sim J_Y\times\prod_L A_L.
\end{equation}
Indeed, in $\Q[\Delta]$ put $e_U=|U|^{-1}\sum_{\sigma\in U}\sigma$.
The projectors $e_\Delta$ and $e_L-e_\Delta$ are orthogonal and sum to one:
each nontrivial character of $\Delta$ has a unique hyperplane kernel.
Their images in the rational endomorphism algebra give
\eqref{eq:prym}. Newton slope multisets and $p$-ranks are additive
under this isogeny.

Finally, since $p\ne2$, Kummer theory identifies the unramified square
classes on a curve $Y$ with $J_Y[2](k)$: a function with divisor $2\mathfrak d$
gives the class $[\mathfrak d]$. A function with even divisor and trivial class
is a square, since $k$ is algebraically closed. Thus the maximal
connected unramified elementary abelian $2$-cover has degree
$2^{2g(Y)}$, and every automorphism of $Y$ lifts to it.

\subsection{Newton polygons}
The $2r$ slopes of an abelian variety of dimension $r$ lie in $[0,1]$
and are symmetric under $\lambda\mapsto1-\lambda$. The multiplicity of
zero is its $p$-rank. Ordinary means $0^r\oplus1^r$, and supersingular
means $(1/2)^{2r}$; see \cite[\S\S1.1,1.16,1.18]{CO}.
For $A/\F_{q_0}$, where $q_0=p^a$, write $\pi_{q_0}$ for $q_0$-power Frobenius.
The slopes are $v_p(\alpha)/a$ for its eigenvalues $\alpha$, counted
with multiplicity, with $v_p(p)=1$ \cite[\S4.49]{CO}.
For a smooth projective curve $Z/\F_{q_0}$, the trace formula is
\[
 \#Z(\F_{q_0^i})=q_0^i+1-
 \operatorname{Tr}(\pi_{q_0}^i\mid V_\ell J_Z),\qquad \ell\ne p.
\]
Together with the Hasse--Weil theorem \cite[\S\S9.1--9.2]{HK}, this
shows that a curve maximal over $\F_{q^2}$ has every Frobenius
eigenvalue equal to $-q$, and therefore has supersingular Jacobian.

The Hermitian curve $v^q+v=u^{q+1}$ has genus $q(q-1)/2$ and is
maximal over $\F_{q^2}$. For $q\ge3$, its full automorphism group is
$\operatorname{PGU}(3,q)$, of order $q^3(q^3+1)(q^2-1)$, and a
rational point stabilizer has order $q^3(q^2-1)$ \cite[Ch.~12]{HK}.
For $q=p$, this curve is isomorphic over $k$ to $z^p-z=t^{p+1}$.

For an abelian surface $A/\F_{q_0}$, put
$s_i=\operatorname{Tr}(\pi_{q_0}^i\mid V_\ell A)$. Newton's identities and
the reciprocal functional equation give
\[
 \det(1-T\pi_{q_0}\mid V_\ell A)
 =1-s_1T+\frac{s_1^2-s_2}{2}T^2-q_0s_1T^3+q_0^2T^4.
\]
The $p$-adic Newton polygon shows that $A$ is ordinary exactly when
the middle coefficient is a $p$-adic unit.
For the Prym of a separable cover $B\to Y$ defined over $\F_{q_0}$,
trace subtraction gives $s_i=\#Y(\F_{q_0^i})-\#B(\F_{q_0^i})$.

Finally, let $\mathcal E$ be the smooth model of $v^2=F(u)$, where $F$ is
squarefree of degree three or four. Then $\mathcal E$ is ordinary exactly when
the coefficient of $u^{p-1}$ in $F(u)^{(p-1)/2}$ is nonzero
\cite[\S\S2.4,3.1]{AH}.

\section{Ramification and representation estimates}\label{sec:local}

\subsection{Local ramification estimates}
\begin{lemma}\label{lem:tame-stab}
Let $X\to Y=X/N$ be a quotient by a normal $p$-subgroup $N$ of $G$. At a branch point $Q$ of $Y$, let $e$ and $d$ be the inertia order and the different exponent for this cover. If a cyclic prime-to-$p$ subgroup of $G/N$ of order $u$ fixes $Q$, then $u\le d-(e-1)$.
\end{lemma}
\begin{proof}
At a chosen point over $Q$ the stabilizer in the inverse image maps onto the cyclic subgroup, by transitivity on the fiber. Its wild inertia is the inertia group $I$ in $N$. A tame complement of order $u$ exists by Schur--Zassenhaus and acts faithfully on the tangent space. Write $I_j$ for the last nontrivial lower group. In a local parameter, the coefficient of degree $j+1$ embeds $I_j$ additively in $k$ and conjugation by the complement acts by the $j$-th power of the tangent character or its inverse \cite[Ch.~IV]{Serre}. Thus $u/\gcd(u,j)$ divides $|I_j|-1$. Consequently $u\le j(|I_j|-1)\le\sum_{i=1}^{j}(|I_i|-1)\le d-(e-1)$.
\end{proof}

For the numerical local inequality below compare \cite[\S7]{MR}. In that terminology the local genus of a stabilizer $P$ with $P_2\ne1$ is $h_P=\frac12\sum_{i\ge2}(|P_i|-1)$. Their local big action bound gives $|P|\le4ph_P^2/(p-1)^2$ if $|P|>2ph_P/(p-1)$, and the complementary range follows from $h_P\ge(p-1)/2$. We will use \eqref{eq:smallrep} in the induction.
\begin{proposition}\label{prop:defect}
If $\delta=\delta(X)>0$, every $p$-subgroup $S\le G_X$, with no solvability hypothesis on $G_X$, satisfies
\[
 |S|\le \max\left\{\delta,\frac{4p}{(p-1)^2}\delta^2\right\}.
\]
If $S$ is abelian, $|S|\le 2p\delta/(p-1)$. If its action is weakly ramified, $|S|\mid\delta$.
\end{proposition}
\begin{proof}
The weakly ramified assertion follows from \eqref{eq:defect}. Otherwise take $Q$ with $S_2(Q)\ne1$, put $P=S_Q$, $v=[S:P]$, and
\[
 \mathcal R=\sum_{i\ge2}(|P_i|-1)\le 2\delta/v.
\]
Choose $z$ of order $p$ in $Z(P)\cap P_2$, possible since $P_2$ is a nontrivial normal subgroup of a $p$-group. Take an irreducible representation of $P$ nontrivial on $z$, for instance a constituent of the regular representation. Its degree $b$ satisfies $b^2\le |P|/p$ because induction of its central character from $\langle z\rangle$ contains it with multiplicity $b$ by reciprocity.

More generally for \emph{any} such irreducible representation, Lemma~\ref{lem:mono} gives a subgroup $L$ of index $b$ with an inducing character nontrivial on $z$. Indeed $z$ acts as a nonidentity scalar, so it fixes every inducing coset and lies in $L$. The lower groups for the subgroup are $L_i=L\cap P_i$ since a uniformizer upstairs is unchanged. In particular $z\in L_2$, so the upper break of this character is strictly greater than one. It is integral by Hasse--Arf, applied to the cyclic quotient by its kernel and compatibility of upper numbering with quotients \cite[Chs.~IV--V]{Serre}. For clarity, if $j\ge2$ is the last lower index of $L$ on which the character is nontrivial, its upper break is
\[
 1+\frac{1}{|L|}\sum_{i=2}^{j}|L_i|\ge2.
\]
Here $L_0=L_1=L$, and the expression is the Herbrand function of $L$ at $j$. Integrality is used on the cyclic quotient of $L$, without assuming integrality of upper breaks for $P$. For a related use of upper breaks in an abelian quotient, see \cite[Lemma~5.2]{TafPR}. The calculation here is independent of the coefficient field of the character and gives
\begin{equation}\label{eq:smallrep}
 |P|/b=|L|\le\sum_{i=2}^{j}|L_i|
 \le\frac{p}{p-1}\sum_{i\ge2}(|P_i|-1)=\frac{p\mathcal R}{p-1}.
\end{equation}
Combining the two bounds for $b$ yields $|S|\le4p\delta^2/(v(p-1)^2)$. For abelian $S$ use $b=1$ directly.
\end{proof}

\begin{remark}\label{rem:defectsharp}
The quadratic term is sharp already for a one-point Artin--Schreier cover. Put $q=p^e$, $e\ge1$, and $y^p-y=x^{q+1}$. The genus and defect are both $(p-1)q/2$. For each of the $q^2$ roots $a$ of $a^{q^2}+a=0$, the translation $x\mapsto x+a$ lifts in $p$ ways. In fact the polynomial $a x^q+a^q x$ equals $B^p-B$ for $B=-\sum_{i=0}^{e-1}(a^q x)^{p^i}$, and the constant $a^{q+1}$ is absorbed by a constant shift. All lifts form a group of order $pq^2$. Compare the classical genus bound for a point stabilizer \cite[Ch.~11]{HK}.
\end{remark}

\subsection{A zero-rank quotient with a faithful action in cross characteristic}
In the following lemma the dimension is counted over the original finite field. This distinction is important when the central character of an irreducible constituent takes values outside that field.
\begin{lemma}\label{lem:cross}
Let $Y$ have genus $h\ge2$ and $p$-rank zero. Suppose $H\le\Aut(Y)$ has $S=O_p(H)\ne1$ and acts linearly on $\F_l^\kappa$ for a prime $l\ne p$, faithfully on $S$. Put $n=l^\kappa$. Then either $|H|\le60(h-1)$ or
\[
 |H|\le\sqrt n\min\{12h, C(h-1)^{3/2}\}.
\]
\end{lemma}
\begin{proof}
The unique fixed point $Q$ of $S$ is fixed by $H$. Wild inertia is normal in $H$, so $H=S\rtimes T$ where $T$ is cyclic of order $m$ prime to $p$. Write $s=|S|$. By \eqref{eq:defect}, $h\ge s h_0$ with $h_0=g(Y/S)$. The group $T$ acts faithfully on $Y/S$ fixing the image of $Q$: an element inducing the identity on $Y/S$ belongs to the Galois group $S$, and $S\cap T=1$. For $h_0=1$ one has $m\le12$ in odd characteristic \cite[Ch.~11]{HK}. For $h_0\ge2$, Nakajima's abelian bound \cite{Na} gives $m\le4h_0+4$. Thus $sm\le12h$ if $h_0>0$.

Let $h_0=0$. Take a coordinate $x$ with branch point infinity, so a generator of $T$ acts by $x\mapsto\zeta x$ for $\zeta$ of order $m$. For $0\ne\chi\in\operatorname{Hom}(S,\F_p)$, the curve $Y/\ker\chi$ has an Artin--Schreier equation $y^p-y=F(x)$ with constant term zero and all exponents prime to $p$. If $j=\deg F$, then
\begin{equation}\label{eq:J}
 s(j-1)\le \frac{2ph}{p-1}\le3h,\qquad
 m\le j\,|T\cdot\chi|.
\end{equation}
Indeed the intermediate genus is $(p-1)(j-1)/2$, and all intermediate $p$-ranks are zero. Apply \eqref{eq:defect} to $\ker\chi$. Normalize $y$ by $\sigma(y)-y=\chi(\sigma)$ for $\sigma\in S$. An element fixing $\chi$ sends $y$ to $y+R(x)$, since the difference is invariant under $S$. Thus $F(\zeta^i x)-F(x)=R^p-R$ for its multiplier $\zeta^i$. By the pole orders and the missing constant term this difference vanishes. In particular $(\zeta^i)^j=1$.

As $h>0$, \eqref{eq:defect} gives $S_2(Q)\ne1$. Take $z$ of order $p$ in $Z(S)\cap S_2(Q)$. Over $\overline{\F}_l$ choose an irreducible constituent $V$ on which $z$ acts nontrivially. This uses faithfulness. Only the restriction to $S$ needs to be semisimple, even when $l\mid m$. The dimension $b$ of $V$ is a power of $p$, and the central-character argument and \eqref{eq:smallrep} give
\begin{equation}\label{eq:degree}
 pb^2\le s\le\frac{2p}{p-1}bh,\qquad h\ge(p-1)b/2 .
\end{equation}
For $h=2$ this forces $b=1$, $s\le6$, hence $s\le5$, and $m\le4h+4$ on $Y$. This gives the first alternative.

Suppose $h\ge3$. If $b=1$, a power of the character of $V$ has order $p$ and orbit size at most $\kappa$. Identify $\mu_p(\overline{\F}_l)$ with $\F_p$ additively. For this character \eqref{eq:J} and \eqref{eq:degree} give $sj\le6h$, hence
\[
 sm/\sqrt n\le 6h\kappa/2^{\kappa/2}\le 18h/\sqrt8<9h .
\]
Here $\kappa/2^{\kappa/2}$ is maximal at $\kappa=3$ by consecutive ratios. The inequality $9h\le C(h-1)^{3/2}$ holds for $h\ge3$, with equality at three.

Let $b\ge3$. By Lemma~\ref{lem:mono} take a linear character $\chi$ of order $p$ in $\End(V)$. Write $d=\ord_p(l)$ and let $t$ be the number of distinct Frobenius orbits of isomorphism classes meeting $T\cdot V$. We claim
\begin{equation}\label{eq:packets}
 \kappa\ge tdb,\qquad |T\cdot\chi|\le t(b^2-1).
\end{equation}
Indeed, all Frobenius conjugates occur since the module is defined over $\F_l$. Distinct Frobenius orbits of irreducible constituents contribute disjoint summands to its semisimplification, so their dimensions add. The scalar of $z$ on $V$ is a primitive $p$-th root. Each translate has such a scalar at the corresponding translate of $z$, so its Frobenius orbit has length at least $d$. For an irreducible $W$ of dimension $b$, the linear characters in $\End(W)$ form the group of $\lambda$ with $W\otimes\lambda\simeq W$, by Schur's lemma. For a Frobenius conjugate of $W$, this set of characters is raised to the $l$-th power. This permutes the elements of order $p$ in the group, so the set of order-$p$ characters depends only on the Frobenius orbit of $W$. There are at most $b^2-1$ nontrivial such characters per orbit because $\dim\End(W)=b^2$ and the identity occurs. Each translate of $\chi$ belongs to the corresponding translate of $\End(V)$. This proves \eqref{eq:packets}.

If $j=1$ then $sj\le3bh$ by \eqref{eq:degree}. If $j\ge2$ then $sj\le 2s(j-1)\le6h$. Since $l^d\ge p+1\ge4$, we get
\[
 \frac{sm}{\sqrt n}\le
 3h\,b(b^2-1)\frac{t}{2^{bt}}
 \le3h\frac{b^3-b}{2^b}.
\]
For $b=3$ this is $9h$. For odd $b\ge5$ the last fraction is at most $15/4$ by taking ratios two indices apart, and $h\ge5$. Thus $sm/\sqrt n\le(45/4)h\le C(h-1)^{3/2}$ in this case. Both estimates are at most $12h$.

We record the equality data for later use. If $sm>60(h-1)$ and $sm=C\sqrt n(h-1)^{3/2}$, strictness for $b=1$ and for $b\ge5$ leaves $b=h=p=3$. Equation~\eqref{eq:degree} gives $s=27$. Equality in the last display requires $t=1$ and $\sqrt n=2^3$. As $n=l^\kappa=64$ and $|H|=216$, we obtain $l=2$, $\kappa=6$ and $m=8$.
\end{proof}

\subsection{Two branch points on the line}
\begin{lemma}\label{lem:two-poles}
Let $N\cong(C_p)^\kappa$ have order $n$ and let $X/N$ be a line with exactly two branch points. Suppose a cyclic subgroup of $\Aut(X/N)$ of order $m$ prime to $p$ fixes both points individually and lifts elementwise to the normalizer of $N$. Put $\rho=(g-1)/n$. There exist positive integers $u,v\le3\rho$ such that
\begin{equation}\label{eq:pole-bound}
 m\le \sqrt{uvn}+\max\{u,v\}\le3\rho(\sqrt n+1).
\end{equation}
\end{lemma}
\begin{proof}
Put the branch points at $0,\infty$ with a generator acting by $x\mapsto\zeta x$. Use the reduced Artin--Schreier space $W$ from Section~\ref{sec:prelim}. It has dimension $\kappa$ over $\F_p$, is identified with $\operatorname{Hom}(N,\F_p)$, and is stable under substitution by $\zeta x$. Both signs occur, since inertia at either branch point is detected by some character. Denote the extreme exponents by $u$ and $-v$.

For a degree-$p$ subcover with a pole of order $j$, transitivity of the different gives $d/e\ge (p-1)(j+1)/p$ there for the full cover. Indeed, in a tower of local extensions the different exponents satisfy $d(L/K)=d(L/M)+e(L/M)d(M/K)$; dividing by $e(L/K)$ gives the claimed inequality. At the other branch point $d/e\ge2(p-1)/p$. Thus
\[
 2\rho+2\ge(p-1)(j+3)/p,\qquad j\le\frac{2p\rho+3-p}{p-1}\le3\rho .
\]
This argument also works for an arbitrary Galois $p$-cover with two branch points and any cyclic degree-$p$ subcover.

The coefficient map at $u$ intertwines substitution with multiplication by $\zeta^u$. Its nonzero image is a vector space over $\F_p(\zeta^u)$, so the entire Frobenius orbit of $\zeta^u$ occurs in $W\otimes_{\F_p}k$. The same holds at $-v$. If the two orbits are disjoint of sizes $d,e$, then $d+e\le\kappa$ and
\[
 m\mid u(p^d-1),\quad m\mid v(p^e-1),\quad m^2\le uvn.
\]
Otherwise the common size is $d\le\kappa$ and $\zeta^u=\zeta^{-vp^i}$ for some $0\le i<d$. Thus $m\mid u+vp^i$ and $m\mid v+up^{d-i}$. If $m>\max\{u,v\}$ then $(m-u)(m-v)\le uvp^d\le uvn$, giving \eqref{eq:pole-bound} in all cases.

For $F\in W$ let $a(F)$ be the sum over its poles of one plus the pole order, with $a(0)=0$. We have
\begin{equation}\label{eq:conductor-average}
 2\rho=\frac1n\sum_{F\in W} a(F)-2.
\end{equation}
Indeed $g$ is the sum of the genera of the cyclic degree-$p$ intermediate curves. This is the dimension identity in \eqref{eq:prym} for $Y=\Pp^1$. Each degree-$p$ subcover has genus $(p-1)(a(F)-2)/2$ and occurs $p-1$ times among nonzero $F$. This proves \eqref{eq:conductor-average}.
\end{proof}

\section{The finite bound and the genus-five equality}\label{sec:solv}
Recall that $B(g)/(g-1)=\max\{80,C\sqrt{g-1}\}$ is nondecreasing.
\begin{theorem}\label{thm:solv}
If $f(X)>0$ or $O_p(G)=1$, then $|G|\le B(g)$.
\end{theorem}

We prove the two alternatives together. If $N$ is minimal normal in $G$ and $Y=X/N$, the obstruction to induction is the possibility that $f(Y)=0$ and $O_p(G/N)\ne1$. When $N$ is a $p$-group, a branch orbit away from the unique fixed point resolves this obstruction. For $N$ of order prime to $p$, we choose it only when $O_p(G)=1$. In that case $O_p(G/N)$ acts faithfully on $N$. The proof below treats these cases separately.
\subsection{Induction on the genus}
\begin{proof}[Proof of Theorem~\ref{thm:solv}]
Argue by strong induction for the union of the two hypotheses. The trivial group needs no proof. If $O_p(G)\ne1$, choose a minimal nontrivial normal subgroup $N$ contained in it. Otherwise choose any minimal nontrivial normal subgroup. Solvability gives $N\cong(C_l)^\kappa$ for some prime $l$. Write
\[
 n=|N|,\quad H=G/N,\quad Y=X/N,\quad h=g(Y),\quad \rho=(g-1)/n.
\]
Then $H$ acts faithfully on $Y$, $h<g$ and $\rho\ge h-1$. We record two consequences of the choice of $N$.
\begin{enumerate}
\item If $l=p$, then $f(X)>0$. If also $f(Y)=0$, at least two points of $Y$ are branched in $X\to Y$, since with at most one branch point Deuring--Shafarevich gives $f(X)-1\le-1$.
\item If $l\ne p$, then $O_p(G)=1$ and $O_p(H)$ acts faithfully on $N$ by conjugation. Indeed conjugation factors through $H$ since $N$ is abelian. The kernel $K$ of the restriction to $O_p(H)$ is normal in $H$. Its inverse image in $G$ is a central extension of the $p$-group $K$ by $N$. It is a direct product by Schur--Zassenhaus. Its unique Sylow $p$-subgroup is characteristic there and normal in $G$. Thus $K=1$.
\end{enumerate}

\emph{Quotient of genus at least two.}
When $f(Y)>0$ or $O_p(H)=1$, induction gives
\[
 |G|=n|H|\le nB(h)\le B(g).
\]
Otherwise set $S=O_p(H)$ and $s=|S|$. If $l\ne p$, Lemma~\ref{lem:cross} gives
\[
 |G|\le\max\{60n(h-1),C(n(h-1))^{3/2}\}\le B(g).
\]
Suppose $l=p$. The group $H=S\rtimes C_m$ fixes the unique fixed point of $S$ and $m\le4h+4$ by \cite{Na}. Some branch point of $X\to Y$ is outside that point. Its $H$-orbit has length $a\ge s$, its stabilizer is cyclic of order prime to $p$ and its different exponent and inertia order satisfy $d/e\ge4/3$. Riemann--Hurwitz and Lemma~\ref{lem:tame-stab} give
\[
 a\,d/e\le 2(\rho+1-h),\quad |H|\le ad\le2n\rho,\quad
 s\le\tfrac32(\rho+1-h).
\]
Thus
\begin{equation}\label{eq:higher}
 |H|\le\min\{2n\rho,6(\rho+1-h)(h+1)\}
 \le\min\{2n\rho,\tfrac32(\rho+2)^2\}.
\end{equation}
The geometric mean gives $|H|\le\sqrt3(1+2/\rho)\rho\sqrt{n\rho}$. Since $\rho\ge1$, this suffices.

\emph{Elliptic quotient.}
The cover is branched. If there are $b$ branch points then $2\rho\ge b/2$. The stabilizer of a point on an elliptic curve has order at most $12$ in odd characteristic. A branch orbit therefore has at least $|H|/12$ points, by orbit--stabilizer. Thus $|H|\le12b\le48\rho$.

\emph{Rational quotient.}
Let $b$ be the number of branch points of $X\to Y$. If $l=p$, then $b\ge2$ and Deuring--Shafarevich gives $\rho\ge2b/3-1$. In particular $b\le6\rho$, and $b\le3\rho$ if $b\ge3$. If $l\ne p$, each inertia order is $l$ and $2\rho=-2+b(1-1/l)>0$. Thus $b\ge3$. For $b=3$ one has $l\ge5$, $\rho\ge1/5$ and $|H|\le6$ by faithfulness on the three points. For $b=4$ one has $l\ge3$ and $\rho\ge1/3$. For $b\ge5$ one has $\rho\ge(b-4)/4$. Having disposed of $b=3$ when $l\ne p$, we can assume from now on $\rho\ge1/4$ and $b\le20\rho$.

Apply the description of solvable subgroups of $\operatorname{PGL}_2(k)$ in Section~\ref{sec:prelim}. If $H$ normalizes a Klein four-group, its orbits have even size, so the branch number $b$ is even. Hence $\rho\ge1/3$ and $|H|\le24\le72\rho$. The trivial group satisfies the same estimate.

If $H$ preserves a pair, its pointwise stabilizer is cyclic of order $m$ prime to $p$ and index at most two. A branch point outside the pair gives $|H|\le2b\le40\rho$. Otherwise $b=2$ and $l=p$. Lemma~\ref{lem:two-poles} gives $|H|\le6\rho(\sqrt n+1)$. For $n\le144$ this is at most $78\rho$. For $n>144$, the two inertia groups generate $N$ since the line has no nontrivial unramified cover and $N$ is abelian. One has order at least $\sqrt n$ and the other at least three. Thus $\rho\ge1-1/\sqrt n-1/3>1/2$, and
\[
 6(\sqrt n+1)\le(13/2)\sqrt n < C\sqrt{n\rho}.
\]

It remains to consider the affine case $H=A\rtimes C_m$, where $A$ is the full translation subgroup of order $q>1$. After a change of origin the complement acts by scalars, with $m\mid q-1$. There is a finite branch point, so $b\ge q$.

If $l\ne p$, then $A$ acts faithfully on $N$. A nontrivial character of $A$ occurs after scalar extension, and its orbit has size $m$ since multiplication by $\zeta^i-1$ is bijective on $A$ for each nonidentity scalar $\zeta^i$. Thus $m\le\kappa$. For $q\le5$, $|H|\le4b\le80\rho$. Equality requires $q=b=5$, $m=4$, $l=2$ and $\rho=1/4$. For $q=7$ we have $|H|\le42\le56\rho$ since $b\ge7$. For $q\ge9$,
\begin{equation}\label{eq:affine}
 \frac{|H|}{\rho\sqrt{n\rho}}
 \le\frac{8q}{(q-4)^{3/2}}\frac{\kappa}{2^{\kappa/2}}
 \le\frac{8\cdot9}{5^{3/2}}\,\frac{3}{\sqrt8}<C .
\end{equation}
Here $\kappa/2^{\kappa/2}$ is maximal at $\kappa=3$ by consecutive ratios.

If $l=p$, then $b\ge q\ge3$. A finite branch point outside $A$ has orbit of length $qm$ because the fixed point of a nontranslation $x\mapsto\zeta^i x+a$ belongs to $A$. This gives $|H|\le b$. Otherwise the finite branch set is exactly $A$, with stabilizer order $m$ at zero. Denote the inertia and different data there by $e,d$. Lemma~\ref{lem:tame-stab} gives
\begin{equation}\label{eq:affinep}
 |H|=qm\le qd\le 2e(\rho+1)\le4n\rho,\qquad
 |H|\le q^2\le9\rho^2 .
\end{equation}
Taking the geometric mean gives $|H|\le6\rho\sqrt{n\rho}$. This completes the induction, including the base genus.
\end{proof}

The estimates used in the proof are collected in
Table~\ref{tab:terminal-bounds}. Here $w=n\rho$, and $b$ denotes the
number of branch points of $X\to Y$. In the affine cases,
$H=A\rtimes C_m$ and $q=|A|>1$. The cases are taken in the order used in the proof. \begin{table}[!htbp]
\centering
\small
\renewcommand{\arraystretch}{1.18}
\begin{tabular}{@{}p{0.65\textwidth}p{0.29\textwidth}@{}}
\toprule
Case & Bound for $|G|$\\
\midrule
$h\ge2$, $f(Y)=0$, $O_p(H)\ne1$, $l\ne p$
 & $\max\{60w,Cw^{3/2}\}$\\
$h\ge2$, $f(Y)=0$, $O_p(H)\ne1$, $l=p$
 & $3\sqrt3\,w^{3/2}$\\
$h=1$
 & $48w$\\
$h=0$, $l\ne p$, $b=3$
 & $30w$\\
$h=0$, $H$ normalizes a Klein four group, or $H=1$
 & $72w$\\
$h=0$, $H$ preserves a pair, with a branch point outside it
 & $40w$\\
$h=0$, $l=p$, $b=2$, $H$ preserves the branch pair,
 $n\le144$
 & $78w$\\
$h=0$, $l=p$, $b=2$, $H$ preserves the branch pair,
 $n>144$
 & $<\dfrac{13}{\sqrt2}w^{3/2}$\\
$h=0$, $H$ affine, $l\ne p$, $q\le5$
 & $80w$\\
$h=0$, $H$ affine, $l\ne p$, $q=7$
 & $56w$\\
$h=0$, $H$ affine, $l\ne p$, $q\ge9$
 & $\dfrac{108}{5\sqrt{10}}w^{3/2}$\\
$h=0$, $H$ affine, $l=p$, with a finite branch point outside $A$
 & $3w$\\
$h=0$, $H$ affine, $l=p$, with finite branch set $A$
 & $6w^{3/2}$\\
\bottomrule
\end{tabular}
\caption{The cases in which the proof does not apply induction to $(Y,H)$.}
\label{tab:terminal-bounds}
\end{table}

The case $h\ge2$ in which the quotient
satisfies \eqref{eq:standing} is the inductive step; it gives
\begin{equation}\label{eq:induction-strict}
 |G|\le nB(h)
 \le\max\left\{80w,\frac{C}{\sqrt n}w^{3/2}\right\}.
\end{equation}

For the second row, \eqref{eq:higher} and $\rho\ge1$ give the
coefficient $3\sqrt3$. In the eighth row, $\rho>1/2$ gives
\[
 \frac{|G|}{w^{3/2}}
 =\frac{|H|}{\rho\sqrt{n\rho}}
 \le\frac{6(1+1/\sqrt n)}{\sqrt\rho}
 <\frac{13}{\sqrt2}<C.
\]
The coefficient in the eleventh row is the right side of
\eqref{eq:affine}. All other rows are the linear estimates or
\eqref{eq:affinep} already proved above. In particular, all the displayed
coefficients of $w^{3/2}$ are strictly smaller than $C$, except in the
first row. All the linear coefficients are strictly smaller than $80$,
except in the ninth row.

\subsection{The optimal uniform coefficient}
\begin{theorem}\label{thm:attain}
Under the hypotheses of Theorem~\ref{thm:solv},
\[
 \frac{|G|}{(g+1)^{3/2}}\le\frac{320}{6^{3/2}} .
\]
Equality holds precisely for the following action, up to isomorphism. The characteristic is five, $g=5$, and $X$ is the smooth curve with function field
\begin{equation}\label{eq:five}
 k(x)\left(\sqrt{\frac{x-i}{x}}\ :\ i=1,2,3,4\right).
\end{equation}
The group is the full automorphism group and consists of all lifts of $x\mapsto ax+b$ for $a\in\F_5^\times$ and $b\in\F_5$. This curve is ordinary. The two coefficients in $B(g)$ are separately best possible even under the hypothesis $f(X)>0$.
\end{theorem}
\begin{proof}
The function $(x-1)/(x+1)^{3/2}$ on $x>1$ has its unique maximum at $x=5$, and $C<320/6^{3/2}$. Thus equality requires $g=5$ and $|G|=320$.

Suppose $2\le g\le5$ and $|G|=80w$. Since $w\le4$, every term
$Kw^{3/2}$ in Table~\ref{tab:terminal-bounds}, with $K\le C$, is at most
$2Cw<80w$. The only possible terminal case is therefore the affine case with $l\ne p$ and $q\le5$.
Equality in
\[
 |H|=qm\le4q\le4b\le80\rho
\]
forces
\[
 p=q=b=5,\qquad m=4,\qquad l=2,\qquad \rho=\frac14.
\]
The inequality $m\le\kappa$ gives $n=2^\kappa\ge16$, so
$w=n/4\ge4$. An inductive step would require
$w=n(h-1)$ and $|H|=80(h-1)$, giving the same equality in a smaller
genus. Repeating this step must reach a terminal case, whose genus is
at least five. Thus no equality is possible below genus five, and in
genus five the terminal case itself occurs, with $\kappa=4$.

The branch set is one orbit of the translations, so it can be taken to be $\F_5$. A fractional linear transformation taking three distinct points of $\F_5$ to points of $\F_5$ belongs to $\operatorname{PGL}_2(\F_5)$. If it preserves the five affine points, it fixes infinity. Hence the stabilizer of the branch set is $\operatorname{AGL}_1(\F_5)$.

The square classes in $k(x)$ unramified outside $\F_5$ are identified by their odd valuations with the even subsets of $\F_5$, using symmetric difference. Indeed a rational function with even divisor is a square. These classes have dimension four, with basis the classes of $(x-i)/x$. Thus Kummer theory gives exactly \eqref{eq:five}, and every affine transformation above lifts since it preserves the space of classes. There are $16\cdot20=320$ lifts in total. They form a solvable group. Riemann--Hurwitz gives $2g-2=16(-2+5/2)=8$.

Of the fifteen quadratic subcovers, ten are rational and five are elliptic. By translation the elliptic curves are isomorphic to $y^2=x^4-1$. The coefficient of $x^4$ in $(x^4-1)^2$ is $-2\ne0$ in characteristic five, so these are ordinary. The five elliptic quotient Jacobians give the Jacobian up to isogeny by \eqref{eq:prym}. Hence $f(X)=5$. This also forces the first coefficient in $B(g)$.

The model \eqref{eq:five} is a generalized Fermat curve of type $(2,4)$, also called a Humbert curve. For the general normalizer and uniqueness questions see \cite{Hid}. We give a direct proof of descent for every automorphism in this particular characteristic. In $\Pp^4$ with coordinates $Z_i$ indexed by $i\in\F_5$, take the inverse image under coordinatewise squaring of the line
\[
 [A:B]\longmapsto [A-iB]_{i\in\F_5}.
\]
The three defining quadrics are a basis of the space
\[
 \sum_i c_i Z_i^2,\qquad \sum_i c_i=\sum_i i c_i=0 .
\]
The squaring map is finite. The generic fiber over the line gives the field \eqref{eq:five} with $x=A/B$. At most one coordinate vanishes at any point of the inverse image. Thus no nonzero member of the space of quadrics has zero gradient there, since its coefficient vector would be supported in at most one position. This proves smoothness by the Jacobian criterion. The intersection is pure of dimension one, and the generic fiber is a field of degree $16$. Thus it is irreducible. Adjunction gives $\omega_X\simeq\mathcal O_X(1)$, and the five coordinates give the complete canonical system. In fact the complete intersection ideal is saturated and generated by those three quadrics, so there are no linear relations and the displayed space exhausts the quadrics containing the curve.

In the projective plane of these quadrics the discriminant consists of the five distinct lines $c_i=0$. Indeed the determinant is $\prod_i c_i$, and no two coordinate forms on the coefficient space are proportional, since a nonzero vector $(A-iB)_i$ cannot be supported in just two positions. The general quadric on each line has rank four, and its one-dimensional radical gives the corresponding coordinate point as vertex. These five vertices are therefore recovered from the discriminant of the canonical net. Every automorphism acts linearly on the canonical model and consequently permutes them. It is represented by a monomial matrix, so it descends under squaring to an automorphism of the line preserving the branch set. The kernel is the deck group. This gives $|\Aut(X)|=320$.

To show that the second coefficient is necessary, take the Hermitian curve $Y$ in characteristic three,
\[
 v^3+v=u^4 .
\]
It has genus three and a solvable point stabilizer $H$ of order $27\cdot8=216$ \cite[Ch.~11]{HK}. Explicitly the maps
\[
 (u,v)\longmapsto(u+a,v+a^3u+b),\qquad
 a,b\in\F_9,\quad b^3+b=a^4
\]
form a group of order $27$, normalized by $(u,v)\mapsto(cu,c^4v)$ for $c\in\F_9^\times$.
Let $X\to Y$ be the maximal connected unramified elementary abelian $2$-cover. The unramified square classes are identified via half-divisors with $J_Y[2](k)$, a six-dimensional $\F_2$-space. Adjoining all their square roots gives degree $64$, and $H$ lifts because it preserves the space. Thus the group of all lifts is solvable and
\[
 g(X)-1=128,\qquad |G|=64\cdot216=13824=C\,128^{3/2}.
\]

Section~\ref{sec:herm} proves that this curve has $p$-rank $126$, independently of the solvable-group bound. In particular $f(X)>0$. Since $80\cdot128<13824$, this proves sharpness of the second coefficient.
\end{proof}

\section{The four actions and their Newton polygons}\label{sec:models}
We first verify the examples in Theorem~\ref{thm:gap}. The genus, $p$-rank and full group for the standard split examples are also obtained in \cite[Proposition~3.1 and Theorem~5.1]{KMS}. For $d=2$ and parameters algebraic over $\F_p$, the slope calculation follows alternatively from the Hodge polygon criterion of \cite[Corollary~1.3]{Zhu} on each cyclic subcover. We give a direct calculation that works for the graph spaces as well.

\begin{proposition}\label{prop:models}
For every odd prime power $q$ and $c\ne0$, the spaces \eqref{eq:split} and \eqref{eq:graph} give the genera, group orders, ranks and slopes of Theorem~\ref{thm:gap}. The full group of lifts of the indicated transformations is the normalizer of the deck group.
\end{proposition}
\begin{proof}
The reduced spaces have dimension $2a$ over $\F_p$ for $q=p^a$, so the deck group $E$ has order $q^2$. More explicitly, a split model has equations
\[
 u^q-u=x^d,\qquad v^q-v=c/x^d ,
\]
and a graph model has equation
\begin{equation}\label{eq:graphmodel}
 y^{q^2}-y=x^d+(c/x^d)^q .
\end{equation}
For the split equations apply $\sum_{i=0}^{a-1}(\cdot)^{p^i}$ to $ru+sv$ with $r,s\in\F_q$. For the graph equation apply the corresponding sum with $2a$ terms to $ry$ with $r\in\F_{q^2}$. The class of $r(c/x^d)^q$ reduces to $c r^q/x^d$. Thus the displayed equations contain all degree-$p$ subextensions specified by the spaces, and their degrees are at most $q^2$. For $d=1$ the substitution $z=y^q-c/x$ in \eqref{eq:graphmodel} gives $(z^q-y)(y^q-z)=c$.

The only branch points are $0,\infty$. In the split case the two inertia groups have order $q$, and in the graph case both have order $q^2$. Indeed the annihilator of inertia in the character space consists precisely of the classes regular at the relevant point. An element of the normalizer induces a map preserving the branch pair. Such a map lifts exactly when pullback preserves the reduced space. The scalings $x\mapsto\lambda x$ that do so satisfy $\lambda^d\in\F_q^\times$ in the split case and $(\lambda^d)^{q+1}=1$ in the graph case. In the latter case the first projection requires $\lambda^d\in\F_{q^2}^\times$ and the second gives the norm condition. In both cases $x\mapsto\alpha/x$ with $\alpha^d=c$ preserves the space. These are all the maps of the quotient line that preserve the space. Their lifts give the stated orders and the groups are solvable.

Write $M$ for the number of elements of $W$ with two poles. It is $(q-1)^2$ in the split case and $q^2-1$ in the graph case. A nonzero reduced class with $j$ poles, $j=1,2$, gives a degree-$p$ subcover of genus $(p-1)(j(d+1)-2)/2$ and $p$-rank $(p-1)(j-1)$. Each degree-$p$ subcover corresponds to $p-1$ nonzero classes. By \eqref{eq:prym},
\[
 f=M,\qquad 2g=(d-1)(q^2-1)+(d+1)M.
\]
This gives the table and proves ordinarity for $d=1$.

For $d=2$ a single pole gives a supersingular curve. Indeed, after a change of coordinate the equation is $z^p-z=A x^2$, a quotient of $z^p-z=t^{p+1}$ via $x=t^{(p+1)/2}/\sqrt A$. The latter is isomorphic over $k$ to the Hermitian curve, hence supersingular. With two poles the equation is $z^p-z=A x^2+B/x^2$ with $AB\ne0$. Choose $\beta^2=B/A$. The three involutions $x\mapsto-x$, $x\mapsto\beta/x$ and $x\mapsto-\beta/x$ fixing $z$ form, with the identity, a Klein four group with rational quotient $k(z)$. Its quadratic intermediate fields have coordinates $x^2,x+\beta/x,x-\beta/x$, respectively, together with $z$. The quotient with coordinate $x^2$ has two simple poles and gives an ordinary curve of genus $p-1$. The other two quotient equations are
\[
 z^p-z=A\bigl((x+\beta/x)^2-2\beta\bigr),\qquad
 z^p-z=A\bigl((x-\beta/x)^2+2\beta\bigr).
\]
They have quadratic right sides up to a constant and are supersingular. Applying \eqref{eq:prym} first to the Klein group and then to $E$, the number of slopes $1/2$ is
\[
 (q^2-1-M)+2M=q^2-1+M=2(g-f).
\]
The slopes zero and one each occur $M=f$ times. This proves \eqref{eq:npfour}.
\end{proof}

\begin{remark}\label{rem:twoforms}
The graph and split cases can be distinguished by inertia even when their deck groups are abstractly isomorphic. For $d=1$ every nonzero reduced class in a graph space has two simple poles, and its two coefficients are related by Frobenius rather than by a fixed scalar.
\end{remark}

\section{Classification above the explicit bound}\label{sec:high}
Use the choice of $N$ in the proof of Theorem~\ref{thm:solv}. In particular $H=G/N$, $n=|N|=l^\kappa$, $h=g(X/N)$ and $\rho=w/n$. We repeatedly use
\begin{equation}\label{eq:big}
 L=\frac{|H|}{\rho}>\max\{108,\sqrt{2n\rho}\}.
\end{equation}
We first strengthen the estimates needed to exclude the other quotient cases.

\subsection{The quotient of \texorpdfstring{$p$}{p}-rank zero}
\begin{lemma}\label{lem:108}
In the notation of Lemma~\ref{lem:cross},
\[
 \frac{|H|}{h-1}\le\max\{108,\sqrt{2n(h-1)}\}.
\]
\end{lemma}
\begin{proof}
Write $R=|H|/(h-1)$. The cases $g(Y/S)>0$ and $h=2$ follow from the linear bounds in the proof of Lemma~\ref{lem:cross}. Use $b,t$ from that proof. For $b=1$ we have $R\le6\kappa h/(h-1)\le9\kappa$. If $\kappa\le12$ this is at most $108$. Otherwise $9\kappa<\sqrt{2\cdot 2^\kappa}$, by checking $\kappa=13$ and taking consecutive ratios.

For $b>1$ put $a_p=2p/(p-1)$. By \eqref{eq:J}, \eqref{eq:degree} and \eqref{eq:packets},
\begin{equation}\label{eq:twocross}
 R\le a_p b\frac{h}{h-1}\min\{t(b^2-1),4(h+1)\},
 \quad n\ge(p+1)^{bt},\quad h\ge(p-1)b/2 .
\end{equation}
Indeed $sj\le a_p bh$ for $j=1$ by \eqref{eq:degree}, and $sj\le 2a_p h$ for $j\ge2$. For the second member of the minimum use $s\le a_p bh$ and the abelian bound on the complement.

Suppose $b=3$, so $p=3$. For $t=1$ we get $R\le72h/(h-1)\le108$. For $t\ge2$ and $h\ge5$,
\[
 R\le90t\le 2^{3t}\sqrt8\le \sqrt{2n(h-1)} .
\]
The middle inequality holds at $t=2$ and persists by consecutive ratios. If $h=3,4$, then $27\le s\le9h$ forces $s=27$. The sum of $|S_i|-1$ over $i\ge2$ is $2h$ at the unique fixed point. For $h=3$ the last group has order three at index four, giving $m\le8$ by the tangent character argument in Lemma~\ref{lem:tame-stab}. For $h=4$ either a group of order nine occurs only at index two among these terms, or a group of order three persists to index five. Applying Lemma~\ref{lem:tame-stab} to the last nontrivial group gives $m\le\max\{2(9-1),5(3-1)\}=16$. This gives $R\le108$ for $h=3$ and $R\le144<64\sqrt6$ for $h=4$ and $t\ge2$.

For $p\ge5$ one has $b\ge5$ and $h\ge2b$. The first estimate in \eqref{eq:twocross} is at most
\[
 \frac{25}{9}b(b^2-1)t\le 6^{bt/2}\sqrt{18}\le\sqrt{2n(h-1)}.
\]
For the middle inequality start at $(b,t)=(5,1)$. Increasing $t$ multiplies the left side by at most two. Increasing $b$ multiplies it by $(b+2)/(b-1)\le7/4$, less than $\sqrt6$.

There remains $p=3$ and $b\ge9$. For $h\ge12$ the corresponding comparison is
\[
 \frac{36}{11}b(b^2-1)t\le 2^{bt}\sqrt{22}\le\sqrt{2n(h-1)}.
\]
Again it suffices to start at $(9,1)$. For $9\le h\le11$ one has $b=9$ and the other estimate in \eqref{eq:twocross} gives
$R\le108h(h+1)/(h-1)<2048\le\sqrt{2n(h-1)}$.
\end{proof}

\subsection{The remaining quotient cases}
\begin{lemma}\label{lem:terminal}
Under \eqref{eq:big}, either $h\ge2$ and $(Y,H)$ satisfies \eqref{eq:standing}, or $Y$ is rational, $l=p$, and the cover $X\to Y$ has exactly two branch points.
\end{lemma}
\begin{proof}
The rows of Table~\ref{tab:terminal-bounds} with a linear bound are
excluded by $L>108$. The inductive case gives the first alternative of
the lemma, and the two-branch-point case gives the second. If $h\ge2$,
$f(Y)=0$, $O_p(H)\ne1$ and $l\ne p$, Lemma~\ref{lem:108} and
$\rho\ge h-1$ give
\[
 |H|\le\max\left\{108\rho,\sqrt{2n}\,\rho^{3/2}\right\},
\]
contrary to \eqref{eq:big}.

There are three cases left: $h\ge2$ with a zero-rank quotient and
$l=p$; a rational affine quotient with $l\ne p$ and $q\ge9$; and a
rational affine quotient with $l=p$ whose finite branch set is $A$.
We treat them in this order.

First suppose $h\ge2$, $f(Y)=0$, $O_p(H)\ne1$ and $l=p$, and retain the inertia order $e$ used in \eqref{eq:higher}. We have $L\le2e$ and $L\le3(\rho+2)^2/(2\rho)$. Since $\rho\ge1$, \eqref{eq:big} implies $e>54$ and $\rho>12$. Set $a=1+2/\rho$, $z=(h+1)/\rho$ and $c_0=1-1/e$. Returning to the orbit used in \eqref{eq:higher} and keeping $d/e\ge2c_0$ gives
\[
 L\le2e(a-z),\qquad L\le4\rho z(a-z)/c_0 .
\]
The first inequality uses the tame stabilizer bound. The second uses $s c_0\le \rho+1-h$ and $m\le4(h+1)$. Since $z(a-z)^2\le4a^3/27$ for $0\le z\le a$,
\[
 \frac{L^2}{n\rho}\le\frac{32a^3}{27c_0}
 <\frac{32}{27}\left(\frac76\right)^3\frac{54}{53}<2,
\]
contrary to \eqref{eq:big}.

On a rational quotient it remains to exclude the affine case of the induction. When $l\ne p$ we may assume $q\ge9$, where $q$ is the order of the translation subgroup. Then $\rho\ge(q-4)/4>1$ and $L\le4q\kappa/(q-4)\le9\kappa$. The argument for $b=1$ in Lemma~\ref{lem:108} applies.

When $l=p$ we may assume the finite branch set is the translation orbit of zero. Here \eqref{eq:affinep} gives $L\le9\rho$ and $L\le2e(1+1/\rho)$, whence $\rho>12$ and $e>27$. Write $a=1+1/\rho$, $z=q/\rho$, $c_0=1-1/e$. In the proof of Lemma~\ref{lem:tame-stab}, the sum over lower indices from one through the last jump already bounds the complement. In particular
\[
 m\le d-(e-1).
\]
Thus $L\le e(2a-c_0z)$ by the different contribution at the $q$ finite points. Also $L\le\rho z^2$ and $c_0z\le a$. The function $z^2(2a-c_0z)$ is increasing on $[0,a/c_0]$, so
\[
 \frac{L^2}{n\rho}\le\frac{a^3}{c_0^2}
 <\left(\frac{13}{12}\right)^3\left(\frac{27}{26}\right)^2<2.
\]
These are the remaining cases in Table~\ref{tab:terminal-bounds}, which proves the lemma.
\end{proof}

\subsection{Two branch points}
\begin{lemma}\label{lem:leading}
In the rational case of Lemma~\ref{lem:terminal}, the action is one of the four in Theorem~\ref{thm:gap}.
\end{lemma}
\begin{proof}
Use $W,u,v,m$ from Lemma~\ref{lem:two-poles}, where $m$ is the order of the subgroup of $H$ fixing both poles individually. Put $s=\sqrt n$. Since $N$ is minimal normal, it is irreducible under $H$ over $\F_p$. Its dual $W$ is therefore irreducible as well, with the action given by inverse pullback. We may equivalently use the substitutions by all elements of $H$.

If $|H|=m$, the kernel of either extreme coefficient map is a proper $H$-submodule. Thus both maps are injective, and every nonzero class has the same two pole orders. With $D=(u+v)/2$, equation~\eqref{eq:conductor-average} gives $\rho=D-(D+1)/n$. By \eqref{eq:pole-bound}, $m\le D(s+2)$ and $L\le3(s+1)$. Hence $s>35$, and
\[
 \frac{L}{\sqrt{n\rho}}
 \le\frac{1+2/s}{(1-2/s^2)^{3/2}}<\sqrt2,
\]
which is impossible.

Thus $|H|=2m$ and $H$ contains an interchange of the poles. In particular $u=v=d$ for some $d\ge1$. Consider the kernels of the coefficient maps at $d$ and $-d$. Their intersection is $H$-invariant and proper, hence zero. The interchange exchanges the kernels, so each contains at most $s$ elements. At each pole, at least a proportion $1-1/s$ of the classes have pole order $d$. Using \eqref{eq:conductor-average} yields
\begin{equation}\label{eq:forced}
 \rho\ge d-(d+1)/s,\qquad
 m\le d(s+1),\qquad m>s\rho^{3/2}/\sqrt2 .
\end{equation}
First $108<L\le6(s+1)$ gives $s>17$. Then $s+1>54\rho/d\ge54(1-2/s)$ gives $s>46$. If $d\ge3$, \eqref{eq:forced} would imply
\[
 1+1/s>\sqrt{3/2}\,(1-2/s)^{3/2},
\]
which fails already at $s=46$ and thereafter. Consequently $d=1$ or $2$.

Let $\eta=\zeta^d$, $M=\ord(\eta)=m/\gcd(m,d)$ and $b=\ord_M(p)$. From \eqref{eq:forced},
\begin{equation}\label{eq:65}
 M\ge m/d>\frac{s}{\sqrt2}(1-2/s)^{3/2}>\frac{13s}{20}.
\end{equation}
Both $\eta$ and $\eta^{-1}$ occur on $W\otimes_{\F_p}k$ by the extreme coefficient maps. If their Frobenius orbits are distinct, then $\kappa\ge2b$ and $M\mid p^b-1$. If $\kappa>2b$, then $M<s/\sqrt p$, contradicting \eqref{eq:65}. Hence $\kappa=2b$ and $M=p^b-1=s-1$, since a proper divisor is too small.

If the two orbits agree, $M>2$ and $-1$ is the element of order two in the group generated by $p$ modulo $M$. Thus $b$ is even, $\kappa\ge b$ and $M\mid p^{b/2}+1$. If $\kappa>b$, then $M\le s/\sqrt p+1<13s/20$. Again equality of dimensions follows, and a proper divisor is impossible. Hence $M=s+1$.

In both cases $s=q$ is a power of $p$. Since $M=m/\gcd(m,d)$ and $d=1,2$, we have $m=M$ or $m=dM$. If $d=2$ and $m=M$, then $m/d\le(s+1)/2<13s/20$, contrary to \eqref{eq:65}. Thus $m=dM$ in both cases. For $d=2$ the substitution $x\mapsto-x$ now belongs to $H$. It preserves the two extreme coefficients, which together determine a class. It therefore fixes $W$ pointwise, so the coefficients of $x$ and $x^{-1}$ vanish. For either $d$ only the terms in $x^d,x^{-d}$ remain.

Identify $W$ with its space of coefficient pairs. We have equality $\kappa=2b$ in the distinct-orbit case and $\kappa=b$ in the common-orbit case. Hence the Frobenius eigenspaces already account for the full dimension of $W$; no further constituents remain. In the distinct-orbit case the two projections are polynomials over $\F_p$ in the diagonal operator with entries $\eta,\eta^{-1}$, by the Chinese remainder theorem. Thus $W$ is the direct sum of two lines over $\F_q$, one on each axis. Rescaling $x$ gives \eqref{eq:split}. In the common-orbit case the first projection is an isomorphism onto a scalar multiple of $\F_{q^2}$. After rescaling $x$, the second coordinate is an $\F_p$-linear function $R$ of the first, with $R(\eta r)=\eta^qR(r)$. Since $\F_p[\eta]=\F_{q^2}$, this gives $R(r)=c r^q$ for $c\ne0$, as in \eqref{eq:graph}. The order in each case is the entire normalizer order in Proposition~\ref{prop:models}. This identifies the action as well as the curve.
\end{proof}

\subsection{The remaining induction step}
\begin{proof}[Proof of Theorem~\ref{thm:gap}]
We prove the classification by strong induction on $g$. Use the choice of $N$ and the notation from the proof of Theorem~\ref{thm:solv}. Lemmas~\ref{lem:terminal} and~\ref{lem:leading} leave only the case $h\ge2$ with $(Y,H)$ satisfying \eqref{eq:standing}. Put $v=h-1$. Since $w\ge nv$,
\[
 \frac{|H|}{v}\ge L>\max\{108,\sqrt{2nv}\}.
\]
Thus the induction hypothesis applies to $(Y,H)$, and this action belongs to the table.

In every row $|H|/v\le2q+6$ for $q\ge3$, so $q>51$. In this range $|H|/v<2q+3$. If $d=2$, then $v\ge2q^2-3q$ and $n\ge2$, giving
\[
 \sqrt{2nv}\ge2\sqrt{2q^2-3q}>2q+3.
\]
This is impossible. If $d=1$ and $n\ge3$, then
\[
 \sqrt{2nv}\ge\sqrt{6(q^2-2q)}>2q+3,
\]
which is again impossible. Hence $d=1$ and $n=2$.

Since $p$ is odd, $N\cong C_2$ has order prime to $p$. By the choice of $N$, the group $O_p(H)$ acts faithfully on $N$. But $\Aut(C_2)=1$, so $O_p(H)=1$. This contradicts the nontrivial normal deck group of order $q^2$ in every row of the table. The remaining induction step is therefore impossible, and Lemma~\ref{lem:leading} proves the classification.

Every action in the table satisfying \eqref{eq:high} has $q>51$, by the same bound $|G|/w\le2q+6$. Hence Theorem~\ref{thm:full} gives $G=G_X$. Its assertion for the four models is proved independently of this induction.

The genus, rank and Newton polygon statements follow from Proposition~\ref{prop:models}. In every row $w<dq^2$ and $|G|/w>2q$, so
\[
 \sqrt{2w}<\sqrt{2d}\,q\le2q<\frac{|G|}{w}.
\]
Also $|G|/w\to\infty$ with $q$. Thus every row satisfies \eqref{eq:high} for all sufficiently large $q$.

Finally, Theorem~\ref{thm:hermitian} gives an action with $L=108$, $w=128$ and $f=126$. Since $126$ is neither a square nor one less than a square, its rank excludes every row of the table. Moreover $\sqrt{2w}=16<108$. Lowering the coefficient $108$ in \eqref{eq:high} would therefore include this action and invalidate the classification.
\end{proof}

\section{Optimal leading and second terms}\label{sec:limits}
\begin{proof}[Proof of Theorem~\ref{thm:envelopes}]
For brevity write $Q=Q_d(w)$. Direct division gives
\[
 \frac{F_1(w)}w=2Q_1+2+\frac4{Q_1-2},\qquad
 \frac{F_2(w)}w=2Q_2+1+\frac3{2Q_2-3}.
\]
Since $\sqrt w<Q_1-1$ and $\sqrt{2w}<2Q_2-3/2$, these expressions exceed $2\sqrt w+4$ and $\sqrt{2w}+5/2$, respectively. Thus all actions outside \eqref{eq:high} satisfy both estimates strictly whenever the corresponding $F_d(w)>108w$.

For an action satisfying \eqref{eq:high} we have $q>51$, as above. Each split action has order exactly $F_d(w)$. For a graph action,
\[
 \frac{|G|}{w}=2(q+1)+\frac{2(d+1)(q+1)}{dq^2-(d+1)}.
\]
Since $w=dq^2-(d+1)$, we have
\[
 0<2q-\frac{2}{\sqrt d}\sqrt w
 =\frac{2(d+1)/d}{q+\sqrt{w/d}}<\frac4q .
\]
The last fraction in the preceding formula for $|G|/w$ is less than $5/q$. Hence
\[
 \frac{|G|}{w}<\frac{2}{\sqrt d}\sqrt w+2+\frac9q.
\]
As $q>51$, the last two terms are less than $4$ for $d=1$ and less than $5/2$ for $d=2$. The lower estimates for $F_d(w)/w$ at the start of the proof now give $|G|<F_d(w)$ for a graph action, while $|G|/w>2\sqrt{w/d}$. In either row with $d=2$ we have $|G|/w<2q+3<2\sqrt w+4$. This also proves the first estimate for those rows. These comparisons give both equality assertions.

Finally $Q_d=\sqrt{w/d}+(d+1)/(2d)+O(w^{-1/2})$. Substitution gives the two expansions. In each split family, let $q$ run through the powers of a fixed odd prime. These equality cases show first that the leading coefficient cannot be decreased, and then that the coefficient of $w$ cannot be decreased while the leading coefficient is fixed.
\end{proof}

\begin{corollary}\label{cor:limits}
In each limit below, the limsup is taken over pairs $(X,G)$ of increasing genus, with $G\le\Aut_k(X)$ solvable and subject to the indicated conditions. The characteristic may be fixed at any odd prime or allowed to vary. Then
\[
 \limsup_{g\to\infty}\frac{|G|}{(g-1)^{3/2}}=
 \begin{cases}
 2 & \text{under \eqref{eq:standing}, or just for ordinary curves},\\
 \sqrt2 & \text{under \eqref{eq:standing} with $f<g$, or just for $0<f<g$}.
 \end{cases}
\]
For every $\varepsilon>0$ only the first two rows can occur if \eqref{eq:standing} holds, $|G|>(\sqrt2+\varepsilon)w^{3/2}$ and $w>\max\{108^2/2,9/\varepsilon^2\}$.
\end{corollary}
\begin{proof}
The limits follow from Theorem~\ref{thm:envelopes} and the families attaining equality. For the last assertion $Q_2>54$ in the stated range, and
\[
 2Q_2-\sqrt{2w}=\frac{6Q_2}{2Q_2+\sqrt{2w}}<\frac85 .
\]
Hence $F_2(w)/w<\sqrt{2w}+3$, which proves the claim.
\end{proof}

\begin{corollary}\label{cor:np}
Suppose \eqref{eq:standing} holds. If the Newton polygon has a slope outside $\{0,1/2,1\}$, or if $(g-1,f)$ is absent from the table for all powers of $p$, then
\[
 |G|\le\max\{108(g-1),\sqrt2\,(g-1)^{3/2}\}.
\]
In particular this applies to every solvable $G$ with $O_p(G)=1$ on a curve of $p$-rank zero.
\end{corollary}
\begin{proof}
The two tests are the contrapositive of Theorem~\ref{thm:gap}. Each entry in the rank column is positive.
\end{proof}

\section{From the normalizer to the full group}\label{sec:two}
We now show that the subgroup in Theorem~\ref{thm:gap} is the full automorphism group. The argument treats the split and graph spaces simultaneously. The split cases include the full-group computations in \cite{KMS,MZ}, and the ordinary graph case with $c=1$ and $q>7$ occurs in \cite[Theorem~5.1]{BNZ}. We allow all nonzero parameters and include the quadratic graph family.

\subsection{An orbit calculation}
\begin{lemma}\label{lem:orbit}
Let $E$ be a nontrivial $p$-subgroup of $\Gamma=\Aut_k(X)$ with rational quotient and exactly two branch points. Assume the inertia groups at the two fibers have the same order $a$, with a single lower jump $d\ge1$ in both fibers. Put $D=N_\Gamma(E)$, and write $D^0$ for the inverse image of the subgroup fixing the two branch points individually. Set $m=|D^0/E|$. Suppose either $a=|E|$ or $m=d(a-1)$. Then $E$ is a Sylow $p$-subgroup of $\Gamma$. Suppose further that $D$ interchanges the two fibers and $d(a-1)-1<am$. If $\Gamma\ne D$, then for some integer $b\ge1$ the index and the remaining ramification order satisfy
\begin{equation}\label{eq:integral}
 [\Gamma:D]=1+ba,\qquad
 e=\frac{am}{d(a-1)-1}\left(1+\frac1{ba}\right).
\end{equation}
Here $e$ is the ramification index of the unique tame branch point of $X\to X/\Gamma$, in particular an integer prime to $p$.
\end{lemma}
\begin{proof}
Put $n=|E|$. The group $D^0/E$ acts faithfully by scalings on the quotient line, hence is cyclic of order prime to $p$. Also $[D:D^0]\le2$, and $p$ is odd. If $E<S$ for a Sylow $p$-subgroup $S$ of $\Gamma$, the normalizer condition would give $E<N_S(E)$, contradicting $p\nmid[D:E]$. Thus $E$ is Sylow.

Take $P$ in either distinguished fiber. The first ramification group $\Gamma_1(P)$ contains $E_P$ and is contained in a conjugate of $E$. The largest stabilizer in any conjugate of $E$ has order $a$, so $\Gamma_1(P)=E_P$. Transitivity of $E$ on each fiber gives $|D_P|=am$. When $a=n$ the whole point stabilizer normalizes $\Gamma_1(P)=E$. Otherwise, the action of the tame complement on the last lower group gives $|\Gamma_P/E_P|\le d(a-1)=m$ as in Lemma~\ref{lem:tame-stab}. In either case $\Gamma_P=D_P$.

The quotient $X/\Gamma$ is rational since it is dominated by $X/E$. Every point with nontrivial wild inertia is in a translate of one of the distinguished fibers: its nontrivial $p$-subgroup lies in a Sylow subgroup conjugate to $E$, and the nontrivial stabilizers in $E$ occur only over the two branch points. Write
\[
 r=\frac{d(a-1)-1}{am},\qquad t=[\Gamma:D].
\]
Riemann--Hurwitz for $X/E$ gives $w=nm r$, so $r>0$. The different exponent for the full action at $P$ is $am-1+d(a-1)$ and its normalized contribution is $1+r$.
 
Assume now that the fibers lie in a single $D$-orbit, $r<1$ and $t>1$. There is one wild branch point. The sum of the remaining contributions is
\[
 2+\frac{r}{t}-(1+r)=1-r(1-1/t).
\]
This number lies strictly between zero and one. Every tame contribution is at least $1/2$, so there is exactly one such branch point and $1/e=r(1-1/t)$. The wild orbit has length $2nt/a$. Removing the two original fibers leaves $2n(t-1)/a$ points on which $E$ acts freely. Hence $a\mid2(t-1)$, and since $a$ is odd we get \eqref{eq:integral}.
\end{proof}

\begin{theorem}\label{thm:full}
For every $q>7$ each of the four groups in Theorem~\ref{thm:gap} is the full geometric automorphism group of its curve. In particular $G=G_X$ whenever \eqref{eq:standing} and \eqref{eq:high} hold. Two curves from the table with $q>7$ are isomorphic if and only if their row and $q$ agree and their parameters satisfy $c'/c\in\F_q^\times$.
\end{theorem}
\begin{proof}
Use $E$ from Proposition~\ref{prop:models}, so $D=G^\pm_d(q,c)$ and $m=d(q\pm1)$. The inertia groups have a single jump $d$. Indeed every ramified degree-$p$ character has local conductor $d+1$ by the reduced equations. The characters of inertia all extend to $E$ by linear algebra. Compatibility of upper numbering with quotients therefore gives a single upper jump $d$, which is also the first lower jump. In both cases the interchange lifts and $d(a-1)-1<am$.

For a graph, $a=q^2$. If $D$ were proper, \eqref{eq:integral} would give
\[
 0<e-(q+1)=
 \frac{(q+1)(d+1+d/b)}{dq^2-(d+1)}<1
\]
for $q>7$, which is impossible. For a split space, $a=q$ and $m=d(q-1)$. Here
\[
 e-q=\frac{q+m/b}{m-1}.
\]
If $d=1$ this lies strictly between one and three, so $e-q=2$ and $b=(q-1)/(q-4)$. If $d=2$ it lies strictly between zero and two, so $e-q=1$ and $b=2(q-1)/(q-3)$. Both values $1+3/(q-4)$ and $2+4/(q-3)$ for $b$ are nonintegral for $q>7$. This proves the full-group assertion. The bound $q>51$ from the ratios in the proof of Theorem~\ref{thm:gap} applies to all rows satisfying \eqref{eq:high}.

For fixed $g,f$, the rank determines the sign and $q$ since $(q-1)^2$ is a square and $q^2-1$ lies strictly between consecutive squares. Ordinarity distinguishes $d=1$ from $d=2$. Since $E$ is now the unique Sylow $p$-subgroup, any isomorphism descends to a map preserving the branch pair. Composing with a lifted interchange if necessary, we can take this map to be a scaling $x\mapsto\lambda x$. In the split case the first projection requires $\lambda^d\in\F_q^\times$ and the second changes $c$ by a factor in $\F_q^\times$. In the graph case the first projection requires $\lambda^d\in\F_{q^2}^\times$ and the graph coefficient is divided by $(\lambda^d)^{q+1}$. The norm onto $\F_q^\times$ is surjective. Conversely any permitted scalar factor is obtained this way, since $k$ is algebraically closed, and the resulting identification of spaces lifts.
\end{proof}

\begin{corollary}\label{cor:recover}
For fixed $p$, the Newton polygon of $J_X$ determines the abstract group $G_X$ provided there exists a solvable subgroup satisfying \eqref{eq:standing} and \eqref{eq:high}. More precisely,
\[
 G_X\simeq W^\vee\rtimes D_{2d(q\pm1)},\qquad
 W^\vee=\operatorname{Hom}_{\F_p}(W,\F_p),
\]
where $D_{2m}$ is dihedral of order $2m$. In coefficient coordinates on $W$, the dihedral group is generated by the substitutions in the table with $\lambda=\zeta^d$.
\[
\begin{array}{@{}lll@{}}
\toprule
 &\text{rotation}&\text{reflection}\\
\midrule
 W^-_d &(r,s)\mapsto(\lambda r,\lambda^{-1}s)&(r,s)\mapsto(s,r)\\
 W^+_d &r\mapsto\lambda r&r\mapsto r^q\\
\bottomrule
\end{array}
\]
The action on translations is dual to inverse pullback on $W$.
\end{corollary}
\begin{proof}
The polygon gives $g$ and $f$, hence the row and $q$ by Theorem~\ref{thm:full}. The extension splits by Schur--Zassenhaus. Using the pairing from Section~\ref{sec:prelim}, substitution in \eqref{eq:split} and \eqref{eq:graph} gives the table. Choosing the inverse rotation gives the same abstract action up to an automorphism of the dihedral group. No parameter $c$ occurs in these formulas.
\end{proof}

\subsection{Different groups on a fixed Newton polygon}
The next family shows why Corollary~\ref{cor:recover} needs a lower bound on the group order. All curves in the family have the same Newton polygon, but their full automorphism groups can have different orders.

\begin{proposition}\label{prop:deform}
Fix $q=p^a>7$, $d\in\{1,2\}$ and any injective $\F_p$-linear map $T:\F_{q^2}\to k$. Put
\[
 W_T=\{r x^d+T(r)x^{-d}\mid r\in\F_{q^2}\},\qquad Z=X_{W_T}.
\]
All these curves have $g=d(q^2-1)$, $f=q^2-1$ and polygon \eqref{eq:npfour}. Every automorphism normalizes the deck group and
\[
 2dq^2\le |\Aut_k(Z)|\le2dq^2(q+1).
\]
Both bounds are attained. One may take $T(r)=r^q+A r$ with $A\notin\F_{q^2}$ for the lower bound and $T(r)=r^q$ for the upper bound.
\end{proposition}
\begin{proof}
Every nonzero class has two poles of order $d$. The calculation in Proposition~\ref{prop:models} applies to the individual classes and gives the same slopes as in the graph row. Both inertia groups are the entire deck group $E$ of order $n=q^2$, with jump $d$. With the notation of Lemma~\ref{lem:orbit}, all scalings with $\lambda^d=\pm1$ preserve $W_T$, so $m\ge2d$. Lemma~\ref{lem:two-poles} gives $m\le d(q+1)$.

If $D=D^0$, the two fixed points belong to distinct orbits under $\Aut_k(Z)$. Indeed the first ramification group at either is $E$, so a map interchanging them would normalize $E$. With $r_0=(d(n-1)-1)/(nm)>0$ and $t=[\Aut_k(Z):D]$, Riemann--Hurwitz gives $2+2r_0/t\ge2(1+r_0)$ and $t=1$. If $D$ interchanges the fibers and $t>1$, then $r_0<1$ and \eqref{eq:integral} gives
\[
 0<de-m=\frac{m(d+1+d/b)}{dn-(d+1)}
 \le\frac{d(q+1)(2d+1)}{dq^2-(d+1)}<1 .
\]
The last inequality holds for $d=1,2$ and $q\ge9$. This proves normality and hence the bounds.

The upper bound is attained by Proposition~\ref{prop:models}. For the lower bound, $T(r)=r^q+Ar$ is injective because $A\notin\F_{q^2}$. A scaling preserving $W_T$ requires $\beta=\lambda^d\in\F_{q^2}^\times$ and $T(\beta r)=\beta^{-1}T(r)$ for every $r$. Comparing the independent functions $r^q,r$ gives $\beta^q=\beta^{-1}=\beta$, so $m=2d$. A pole interchange would require $T(\F_{q^2})$ to be a scalar multiple of $\F_{q^2}$. Then for $r\in\F_{q^2}\setminus\F_q$ the ratio $(r^q+Ar)/(1+A)$ would lie in $\F_{q^2}$. This ratio differs from $r$, so solving for $A$ would give $A\in\F_{q^2}$. Thus no interchange lifts.
\end{proof}

\begin{example}\label{ex:59}
In characteristic $59$ suppose that $\NP(J_X)=0^{3480}\oplus(1/2)^{6960}\oplus1^{3480}$. Then $g=6960$ and $w=6959$. If a solvable subgroup has order at least $820986$, it exceeds both thresholds in \eqref{eq:high}. Since $3480=59^2-1$ and $f<g$, the curve is a quadratic graph model. Its full group has order $4\cdot59^2\cdot60=835440$. On the same polygon the lower bound in Proposition~\ref{prop:deform} gives a full group of order $4\cdot 59^2=13924$.
\end{example}

\subsection{Ordinary covers with two fixed points}
The two-dimensional case with a pole interchange occurs in \cite[Theorem~1.7 and Corollary~1.8]{TafGap}. The result below allows arbitrary dimension and does not assume that the two fixed points can be interchanged. It also needs no minimality or large-order hypothesis.

\begin{theorem}\label{thm:normal}
Let $X$ be ordinary of genus $g\ge2$, and suppose a nontrivial
$p$-subgroup $E$ has rational quotient, fixes two points and acts
freely elsewhere. Put $n=|E|$. With $D,D^0$ as in
Lemma~\ref{lem:orbit}, one has
\[
 n=g+1,\qquad |D^0/E|\le\sqrt n+1,\qquad
 |D|\le2n(\sqrt n+1).
\]
Equality in the last estimate occurs precisely for the graph spaces
$W^+_1(q,c)$ with $n=q^2$.
Every automorphism normalizes $E$, except when $p=3$ and $X$ is
isomorphic to
\begin{equation}\label{eq:genus-two-exception}
 v^2=(u^3-u)^2+1.
\end{equation}
This curve has genus two and full automorphism group
$\operatorname{GL}_2(\F_3)$ of order $48$; its normalizer $D$ has
order $12$.
\end{theorem}
\begin{proof}
Deuring--Shafarevich gives $g=n-1$. At either fixed point $E_2=1$
by \eqref{eq:defect}, so $E$ embeds additively in $k$ via the
coefficient of degree two in a uniformizer. Each cyclic degree-$p$
subcover is ordinary by \eqref{eq:defect} and ramified at both
points. Its two reduced poles are therefore simple. Apply
Lemma~\ref{lem:two-poles} with $u=v=1$ to get
$m=|D^0/E|\le\sqrt n+1$.

Now let $n\ge9$. The argument of Lemma~\ref{lem:orbit} shows that
$E$ is Sylow and is the first ramification group at either fixed
point. Any element taking one to the other must normalize $E$.
If $D=D^0$, the two points lie in distinct orbits under
$\Aut_k(X)$. With $r=(n-2)/(nm)$ and
$t=[\Aut_k(X):D]$, Riemann--Hurwitz gives
$2+2r/t\ge2(1+r)$, so $t=1$. Otherwise, if $D$ were proper,
Lemma~\ref{lem:orbit} would give
\[
 e-m=\frac{(2+1/b)m}{n-2}.
\]
For $n\ge25$ this lies strictly between zero and one.
For $9<n<25$ the odd prime power $n$ is prime. The coefficient
space then has dimension one and the multipliers on its two
nonzero projections must coincide, giving $m\le2$. This again
makes the fraction less than one. For $n=9$, $m\le4$ and
$3\nmid m$. The cases $m\le2$ are impossible as before, and
$m=4$ gives a value in $(8/7,12/7]$.

Equality in the bound for $D$ forces $n=q^2$ and $m=q+1$, where
$q=p^a$. In particular $n\ge9$. The order of $p$ modulo $q+1$
equals $2a$, since it divides $2a$ and no exponent at most $a$
works. Both coefficient maps are injective. The common-orbit
argument of Lemma~\ref{lem:leading} gives $W^+_1(q,c)$ after
rescaling. The converse follows from Proposition~\ref{prop:models}.

It remains to consider $n=p\in\{3,5,7\}$. The coefficient space
is one-dimensional, so the curve has an equation
$y^p-y=a x+b/x$, with $ab\ne0$. A preserving scaling has
multiplier $1$ or $-1$, and $x\mapsto b/(ax)$ fixes the reduced
space pointwise. Thus $m=2$ and $|D|=4p$.
The substitution $z=2ax-(y^p-y)$ gives
\[
 z^2=(y^p-y)^2-4ab.
\]
The right side is squarefree of degree $2p$. Hence $X$ is
hyperelliptic. Let $\iota$ be its hyperelliptic involution and
let $\mathcal H$ be the set of its $2p$ fixed points. The two
$E$-fixed points lie over $y=\infty$, which is unramified in
this double cover, so neither belongs to $\mathcal H$.

Put $\Gamma=\Aut_k(X)$ and suppose that $D<\Gamma$.
Lemma~\ref{lem:orbit} again shows that $E$ is Sylow and gives
an integer $b_0\ge1$ such that
\[
 t=[\Gamma:D]=1+b_0p,\qquad
 e=\frac{2t}{b_0(p-2)}.
\]
There is exactly one tame short orbit. The involution $\iota$
is central, so $\mathcal H$ is $\Gamma$-invariant. No point
of $\mathcal H$ is fixed by a nontrivial $p$-element: that
element lies in a conjugate of $E$, whose fixed points are
outside $\mathcal H$. Every point of $\mathcal H$ nevertheless
has a nontrivial stabilizer, containing $\iota$. Thus
$\mathcal H$ is the unique tame short orbit. Its length gives
\[
 2p=\frac{|\Gamma|}{e}=2p b_0(p-2).
\]
Thus $p=3$, $b_0=1$ and $|\Gamma|=48$.

In this remaining case, the group $\overline\Gamma=\Gamma/\langle\iota\rangle$
on the hyperelliptic line has order $24$ and four Sylow
$3$-subgroups. Their fixed points are distinct, since a point
stabilizer has a unique Sylow $3$-subgroup. Put one fixed point
at infinity and write its subgroup as translations by $\F_3$.
The other three points form one translation orbit. A further
translation therefore puts all four at $\Pp^1(\F_3)$.
It follows that $\overline\Gamma=\operatorname{PGL}_2(\F_3)$,
the group of order $24$ preserving this set.
Each of the six branch points has a cyclic stabilizer of order
four. A fixed point of an element of order four in
$\operatorname{PGL}_2(\F_3)$ lies in $\F_9$ and is not
$\F_3$-rational, since a rational point stabilizer has order six.
Thus the branch set is exactly
$\Pp^1(\F_9)\setminus\Pp^1(\F_3)$, the zero set of
$(u^3-u)^2+1$. A double cover of the line is determined over $k$
by its branch set, proving \eqref{eq:genus-two-exception}.

Conversely, the sextic in \eqref{eq:genus-two-exception} is
squarefree, so the curve has genus two. The translations
$u\mapsto u+a$, $a\in\F_3$, fix its two points at infinity and
act freely elsewhere. Their quotient is the rational conic
$v^2=t^2+1$, where $t=u^3-u$.
Deuring--Shafarevich gives $p$-rank two.
To determine its group, write the equation as $V^2=F(U,Z)$ in
weighted coordinates $[U:Z:V]$ of weights $1,1,3$, where
\[
 F(U,Z)=\frac{U^9Z-UZ^9}{U^3Z-UZ^3}
       =U^6+U^4Z^2+U^2Z^4+Z^6.
\]
For every $A\in\operatorname{GL}_2(\F_3)$, substitution of
$A(U,Z)$ multiplies both the numerator and denominator by
$\det(A)$. Thus the linear action on $(U,Z)$, fixing $V$,
preserves the curve. The only matrices inducing the identity on
the $u$-line are $\pm I$. In the weighted coordinates,
$[-U:-Z:V]=[U:Z:-V]$, so $-I$ induces $\iota$, not the identity.
The action is faithful and supplies $48$ automorphisms.
The preceding calculation proves that these form the full group.
\end{proof}

\begin{corollary}\label{cor:normal}
For the covers in Theorem~\ref{thm:normal}, write $W\subset k^2$
for the space of coefficient pairs at $x,x^{-1}$. Let
$\mathcal D$ be generated by
$(r,s)\mapsto(\lambda r,\lambda^{-1}s)$, for $\lambda\in k^\times$,
and $(r,s)\mapsto(s,r)$. Then
\[
 N_{\Aut_k(X)}(E)\simeq
 W^\vee\rtimes\operatorname{Stab}_{\mathcal D}(W).
\]
Outside \eqref{eq:genus-two-exception}, this is the full
automorphism group. Two such curves are isomorphic precisely
when their spaces belong to the same $\mathcal D$-orbit.
\end{corollary}
\begin{proof}
The lifting criterion gives the normalizer quotient, and
Schur--Zassenhaus gives the product, with the dual action on
$W^\vee$. By Lemma~\ref{lem:orbit}, $E$ is a Sylow $p$-subgroup
in every case. An isomorphism of curves can therefore be
followed by an automorphism of the target so that it identifies
the chosen subgroups. It then descends to a map of the line
preserving the branch pair. Such a map lifts precisely when it
identifies the reduced spaces. This proves both directions of
the orbit criterion, including the exceptional curve.
\end{proof}

\subsection{Elementary abelian \texorpdfstring{$p$-groups of order $g+1$}{p-groups of order g+1}}

The next result describes elementary abelian $p$-groups of order $g+1$.
It does not require the standing hypothesis \eqref{eq:standing}.

\begin{theorem}\label{thm:elementary-genus}
Let $n=p^r\ge3$, with $p>2$, and let $X$ have genus $n-1$. Suppose that
$E\le\Aut_k(X)$ is elementary abelian of order $n$. Then $X/E$ is
rational. After a choice of coordinate $x$ on $X/E$, exactly one of
the following holds.
\begin{enumerate}
\item The curve $X$ is ordinary. The group $E$ fixes two points and
acts freely elsewhere. The cover is defined by
\[
 W=\{a x+T(a)x^{-1}:a\in U\},
\]
where $U\subset k$ is an $r$-dimensional $\F_p$-space and
$T:U\to k$ is an injective $\F_p$-linear map. The two branch points
are $0$ and $\infty$, and every nonzero class has a simple pole at
both points.
\item One has $p\ge5$ and $f(X)=0$. The group $E$ fixes one point
and acts freely elsewhere. The cover is defined by
\[
 W=\{a x^3+T_2(a)x^2+T_1(a)x:a\in U\},
\]
where $U\subset k$ is an $r$-dimensional $\F_p$-space and
$T_2,T_1:U\to k$ are $\F_p$-linear maps. The only branch point is
$\infty$, and every nonzero class has a pole of order three there.
\end{enumerate}
Conversely, every space of either form defines a connected cover of
degree $n$, with elementary abelian deck group, genus $n-1$, and the
ramification and $p$-rank stated above.
\end{theorem}

\begin{proof}
If $E$ had no fixed point, every ramified orbit would have length
divisible by $p$. Its contribution to the different degree would
therefore be divisible by $p$. Riemann--Hurwitz would give
$p\mid2n-4$, which is impossible since $p$ is odd. Thus $E$ fixes
a point $P$.

Put $h=g(X/E)$. The different exponent at $P$ is at least
$2(n-1)$, so
\[
 2n-4\ge n(2h-2)+2(n-1)=2nh-2.
\]
Hence $h=0$, and the total different degree is $4(n-1)$.
If $E$ fixes at least two points, their minimum contributions already
sum to $4(n-1)$. There are therefore exactly two fixed points, no
other ramified orbits, and both second lower groups are trivial.
Deuring--Shafarevich gives
\[
 f(X)-1=-n+2(n-1),
\]
so $X$ is ordinary. Place the branch points at $0,\infty$.
Every cyclic degree-$p$ subcover is ramified at both points and has
jump one. Its reduced equation therefore has the form
$z^p-z=a x+b x^{-1}$ with $ab\ne0$. The character space $W$ has
dimension $r$, and both coefficient projections are injective.
Taking $U$ to be the first image gives the map $T$ in (1).

Suppose now that $P$ is the only fixed point of $E$. Write
\[
 \mathcal R=d_P-2(n-1)
   =\sum_{i\ge2}(|E_i(P)|-1),
\]
and let $\mathcal B$ be the total different contribution from the
other orbits. Then
\[
 \mathcal R+\mathcal B=2(n-1).
\]
Each orbit contributing to $\mathcal B$ has length divisible by $p$,
so $p\mid\mathcal B$. As $n$ is divisible by $p$ and $p>2$, we have $\mathcal R\equiv-2\pmod p$, hence $\mathcal R>0$. Thus $E_2(P)\ne1$. Since $E$ is abelian, its irreducible characters have degree $b=1$, and \eqref{eq:smallrep} gives
\[
 \mathcal R\ge\frac{p-1}{p}n.
\]
If another ramified orbit existed, its inertia order $e\ge p$ would
give a contribution of at least
\[
 \frac ne\,2(e-1)\ge2n\frac{p-1}{p}.
\]
It would follow that
\[
 2(n-1)=\mathcal R+\mathcal B
 \ge3n\frac{p-1}{p}\ge2n,
\]
a contradiction. Thus $P$ is the only ramified point.
Deuring--Shafarevich gives $f(X)-1=-n+(n-1)=-1$.

Place the branch point at infinity. The character space $W$ now
consists of reduced polynomials. Each cyclic degree-$p$ subcover
corresponds to $p-1$ nonzero members of $W$. Its genus formula and
\eqref{eq:prym} give
\[
 \sum_{0\ne F\in W}(\deg F-1)=2g(X)=2(n-1).
\]
Let $j_{\max}$ be the largest degree in $W$. If $j_{\max}\ge4$, the kernel of the
coefficient map at $x^{j_{\max}}$ has at most $n/p$ elements. Thus at least
$n-n/p$ members have degree $j_{\max}$, and
\[
 2(n-1)\ge(j_{\max}-1)(n-n/p)
 \ge3n\frac{p-1}{p}\ge2n,
\]
again a contradiction. Hence $j_{\max}\le3$. The genus identity forces
every nonzero member to have degree exactly three. Reducedness then
gives $p\ge5$. The cubic coefficient map is injective; taking its
image as $U$ gives the maps $T_2,T_1$ in (2).

For the converse, either displayed space has dimension $r$, and
every nonzero member is reduced and has a pole. The map
$W\to k(x)/\wp(k(x))$ is therefore injective, so the associated
cover is connected and has degree $p^r=n$.
Every nonzero class is ramified at each of the stated branch points.
The inertia annihilator description in Section~\ref{sec:prelim}
therefore shows that each branch point is totally ramified, with no
other ramification. In either case every cyclic degree-$p$ subcover
has genus $p-1$. There are $(n-1)/(p-1)$ such subcovers, so
\eqref{eq:prym} gives genus $n-1$. Deuring--Shafarevich gives
$p$-rank $n-1$ in (1) and zero in (2), as required.
\end{proof}

\begin{remark}\label{rem:MZ}
The scalar models $L(y)=a x+x^{-1}$ and
$\widetilde L(y)=x^3+bx$ in
\cite[Theorem~1.5, p.~313]{MZ} give special cases of the two spaces
above. In (1), the map $T$ is scalar exactly when $X$ is
hyperelliptic. Indeed, the central hyperelliptic involution descends
nontrivially to the quotient line and acts trivially on $W$. Its
descent cannot be $x\mapsto-x$, whose pullback acts as $-1$ on $W$.
It must therefore be $x\mapsto c/x$, and trivial action on $W$
gives $T(a)=ca$. Conversely, if $T(a)=ca$, the map $x\mapsto c/x$
lifts by fixing the Artin--Schreier generators. It fixes the $2n$
points over $x^2=c$, so its quotient is rational by
Riemann--Hurwitz. In (2), the scalar cubic model corresponds to
$T_2=0$ and $T_1=b\,\mathrm{id}_U$.

A single linearized equation also exists for the graph family:
\[
 y^{q^2}-y=x+c^q x^{-q}.
\]
For every $r\in\F_{q^2}$, reduction gives
\[
 r(x+c^q x^{-q})
 \equiv rx+cr^q x^{-1}\pmod{\wp(k(x))}.
\]
Thus each nonzero cyclic character has two simple poles, although
this common right-hand side has a pole of order $q$ at zero.
The step in \cite[proof of Theorem~4.2, p.~326]{MZ} that chooses
$h(x)$ with two simple poles does not follow from the ramification
of the cyclic characters. Such a choice would make their two
reduced coefficients proportional.

For $p=q=3$ and $c=1$, the substitutions
$z=y^3-1/x$ and $x=z^3-y$ give the model
\[
 (z^3-y)(y^3-z)=1.
\]
Its smooth projective model has $g=f=8$ and full automorphism group
of order $72>4\cdot9$, by Proposition~\ref{prop:models} and
Theorem~\ref{thm:normal}. More generally, those results give
$2q^2(q+1)$ for every ordinary graph, for all odd $q\ge3$.
For $p=n=3$, the exceptional genus-two curve of Theorem~\ref{thm:normal} has $48$ automorphisms.
\end{remark}

\section{The equality case in genus 129}\label{sec:herm}

Let $k$ have characteristic three, let $Y$ be the Hermitian quartic $v^3+v=u^4$ and let $\pi:X\to Y$ be the maximal connected unramified elementary abelian $2$-cover. Let $H$ denote the group of order $216$ in the proof of Theorem~\ref{thm:attain}. Put $P_\infty=[0:1:0]$ and $P_0=[0:0:1]$ in the projective coordinates $[u:v:z]$ of $Y$. The symbol $\sim$ between divisors denotes linear equivalence.

For two-covers of plane quartics and the classical six-pair description of their $2$-torsion see \cite{BL}. Related unramified covers of Hermitian fields appear in \cite[\S5.2]{SXX}. Here we use the geometry of this quartic in characteristic three to recover the ranks of all the Prym surfaces. The full-group calculation will then use the small defect $g-f$.
\begin{theorem}\label{thm:hermitian}
The curve $X$ has genus $129$ and
\[
 \NP(J_X)=0^{126}\oplus(1/2)^6\oplus1^{126}.
\]
Every automorphism of $X$ descends to $Y$, and one has an exact sequence
\[
 1\longrightarrow(C_2)^6\longrightarrow\Aut(X)
 \longrightarrow\operatorname{PGU}(3,3)\longrightarrow1.
\]
In particular $|\Aut(X)|=387072$. The inverse image of $H$ has order $13824$. Up to isomorphism this is the unique action in Theorem~\ref{thm:solv} satisfying
\[
 |G|=C(g-1)^{3/2}>80(g-1).
\]
\end{theorem}

\subsection{The double covers of the quartic}
\begin{lemma}\label{lem:63}
The action of $\Aut(Y)$ on the $63$ nonzero elements of $J_Y[2](k)$ is transitive. More precisely, the map
\[
 \{P,Q\}\longmapsto [2P-2Q],\quad
 P,Q\in Y(\F_9),\quad P\ne Q,
\]
has fibers of size six.
\end{lemma}
\begin{proof}
The $27$ translations in the proof of Theorem~\ref{thm:attain} act transitively on the $27$ affine rational points. Interchanging $v$ and $z$ in $v^3z+vz^3=u^4$ interchanges $P_0$ and $P_\infty$. This proves double transitivity on the $28$ rational points. The line at infinity cuts out $4P_\infty$, so $4P\sim K_Y$ for every rational point by adjunction and transitivity. The class in the statement is symmetric in $P,Q$ and killed by two. It is nonzero since $Y$ is a canonically embedded plane quartic and has no degree-two pencil.

For a fixed nonzero class $\alpha$ every pair in its fiber gives a divisor $2P+2Q$ in $|K_Y+\alpha|$. This system is a pencil by Riemann--Roch. Distinct pairs in the fiber are disjoint, again by the absence of a degree-two pencil. If there are two or more, the pencil is base point free and gives a separable map of degree four to the line, since $3\nmid4$. Its total different has degree $12$. Each pair contributes at least two, so there are at most six pairs in a fiber. As $\binom{28}{2}=378=6\cdot63$, all classes occur six times. Equivariance now proves transitivity.
\end{proof}

\begin{proof}[Proof of the polygon in Theorem~\ref{thm:hermitian}]
All unramified double covers of $Y$ corresponding to nonzero classes are therefore isomorphic over $k$, allowing an automorphism of $Y$. The Prym varieties, defined as the connected kernels of the respective norms, are isomorphic as well. Each has dimension two since an unramified double cover has genus five. As $\operatorname{div}(v)=4P_0-4P_\infty$, we may take the cover $B$ defined by $s^2=v$. The class of its half-divisor is nonzero by Lemma~\ref{lem:63}.

There is a short point count over the prime field and its quadratic extension. The model $u^4=s^6+s^2$ has two rational branches at zero and two at infinity on its normalization. Indeed the residues of $u^2/s$ at zero and of $u^2/s^3$ at infinity are $\pm1$, with ramification index two in each case. For $s\in\F_3^\times$ the right side is $-1$, which is not a fourth power in $\F_3$. Over $\F_9$ four nonzero $s$ satisfy $s^4=-1$ and give one solution each. The remaining four give $-s^2\in\{1,-1\}$, hence four solutions each. Thus
\[
 \begin{array}{c|rr}
 &\F_3&\F_9\\\hline
 Y&4&28\\
 B&4&24
 \end{array}
\]
Let $A$ be the Prym variety of $B/Y$ over $\F_3$. Subtracting point counts in the trace formula, the traces of Frobenius and its square on $A$ are $0$ and $4$. Newton's identities and the functional equation give
\[
 \det(1-T\operatorname{Frob}_3\mid V_\ell A)=1-2T^2+9T^4,\qquad \ell\ne3 .
\]
Its middle coefficient is a $3$-adic unit, so $A$ is ordinary. The curve $Y$ is maximal over $\F_9$, hence supersingular. Formula~\eqref{eq:prym} gives $J_X\sim J_Y\times A^{63}$ over $k$. This proves the polygon and gives $\delta(X)=3$.
\end{proof}

\subsection{Determination of the full group}
\begin{proof}[Proof of the group assertion in Theorem~\ref{thm:hermitian}]
Let $\Gamma$ be the full group of automorphisms of $X$. The Hermitian group $\Aut(Y)=\operatorname{PGU}(3,3)$ has order $6048$ \cite[Ch.~12]{HK}. It preserves the full space of unramified square classes. Its lifts therefore form a subgroup of order $64\cdot6048=387072$ in $\Gamma$. Fix $P$ above $P_\infty$. The stabilizer of $P$ in the group of lifts maps isomorphically to $H$, since the deck group acts simply transitively on the fiber. As the cover is unramified the completed local rings are identified.

The wild subgroup $S$ of $H$ has order $27$. For a nonidentity translation with parameters $a,b$ as above, use the parameter $t=u/v$ at $P_\infty$. The valuations of $u,v$ there are $-3,-4$. We have
\[
 \sigma(t)-t=\frac{a v-a^3u^2-bu}{v(v+a^3u+b)}.
\]
The valuation is two for $a\ne0$ and five for $a=0$. Thus $|S_i|=3$ for $2\le i\le4$ and $S_5=1$.

By Proposition~\ref{prop:defect}, every $3$-subgroup of $\Gamma$ has order at most $27$, since $\delta(X)=3$. Consequently the first ramification group at $P$ in $\Gamma$ is exactly $S$. Lower numbering is compatible with subgroups, so $\Gamma_i(P)=S_i(P)$ for all $i\ge1$. Put $M=|\Gamma_P|/27$. The last lower group has order three and index of last jump four. The local parameter argument in Lemma~\ref{lem:tame-stab} gives $M/\gcd(M,4)\mid2$. Since $8\mid M$, it follows that $M=8$. The different exponent at $P$ is therefore
\[
 d_P=215+26+3\cdot2=247.
\]
Write $h'=g(X/\Gamma)$. In Riemann--Hurwitz, after division by $|\Gamma|$, the remaining branch points contribute
\[
 \sum_{Q\ne\overline P} d_Q/e_Q=
 2-2h'+\frac{256}{|\Gamma|}-\frac{247}{216}
 \le\frac67-2h'.
\]
Thus $h'=0$ and the sum is strictly greater than $185/216$. Every summand is at least $1/2$ and a wild one exceeds one. There is exactly one further branch point, tame of order $e$, with
\[
 185/216<1-1/e\le6/7 .
\]
This forces $e=7$ and equality in the upper bound. Hence $|\Gamma|=387072$ and the group of lifts exhausts $\Gamma$. This proves the exact sequence without requiring a splitting.
\end{proof}

\subsection{Rigidity of the equality in genus 129}
\begin{proof}[Proof of uniqueness in Theorem~\ref{thm:hermitian}]
Use the notation from the induction.
Assume $|G|=Cw^{3/2}>80w$. The inductive step is strict by
\eqref{eq:induction-strict}, since $n>1$. Every row of
Table~\ref{tab:terminal-bounds} except the first is also strict at this
value. Hence
\[
 h\ge2,\qquad f(Y)=0,\qquad O_p(H)\ne1,\qquad l\ne p.
\]
The alternative $|H|\le60(h-1)$ in Lemma~\ref{lem:cross} is excluded
by $|G|>80w$. Its other bound gives
\[
 Cw^{3/2}=|G|
 \le C\bigl(n(h-1)\bigr)^{3/2}
 \le Cw^{3/2}.
\]
Thus $w=n(h-1)$, so $X\to Y$ is unramified, and
\[
 |H|=C\sqrt n\,(h-1)^{3/2},\qquad
 \frac{|H|}{h-1}=\frac{|G|}{w}>80.
\]
The equality calculation in Lemma~\ref{lem:cross} now gives
\[
 p=h=3,\quad n=64,\quad N\simeq(C_2)^6,\quad
 H=S\rtimes C_8,\quad |S|=27,\quad g(Y/S)=0.
\]
In particular, $w=128$ and $g=129$.

Let $Q$ be the fixed point on $Y$ of $S$. By \eqref{eq:defect} the sum of $|S_i(Q)|-1$ for $i\ge2$ equals six. The only possibility is that the same subgroup $U$ of order three occurs for $i=2,3,4$ and $S_5=1$. It is normal in $H$. The lower groups for $U$ are intersections with those of $S$, so \eqref{eq:defect} for $U$ gives $g(Y/U)=0$ since the quotient has $p$-rank zero. The cover $Y\to Y/U$ has a single pole with jump four.

Choose a coordinate $u$ on this line with branch point infinity. The kernel of the action of $H$ on $Y/U$ is $U$, by the Galois correspondence for $k(Y)/k(Y)^U$. Hence $C_8$ acts faithfully on this line. A generator therefore acts by $u\mapsto\xi u$ with $\xi$ primitive of order eight. In a reduced equation $y^3-y=F(u)$ we have $\deg F=4$. The generator acts on the deck group by a scalar $\eta\in\F_3^\times$, so $F(\xi u)=\eta F(u)$ by reduction, as in \eqref{eq:J}. Every exponent must be congruent to four modulo eight. Rescaling both coordinates gives $v^3+v=u^4$. The group $U$ is the group of translations in $v$. Its unique fixed point is the point at infinity of this model. Thus $H$ lies in the stabilizer of that point in $\operatorname{PGU}(3,3)$, of order $6048/28=216$. The orders agree. Finally $J_Y[2](k)$ has dimension six over $\F_2$. Kummer theory identifies the given cover with the maximal one, and $G$ is the full inverse image of the stabilizer. The construction in Theorem~\ref{thm:attain} supplies the converse.
\end{proof}

\begin{proof}[Conclusion of the proof of Theorem~\ref{intro:solv}]
Theorems~\ref{thm:solv} and~\ref{thm:attain} give the two inequalities and the genus-five assertion. Theorem~\ref{thm:hermitian} supplies the positive-rank example and the uniqueness statement for the other coefficient.
\end{proof}

\end{document}